\documentclass[12pt]{amsart}
\usepackage[cp1251]{inputenc} %  под windows, или соответствующая кодировка для других операционных систем
\usepackage[english]{babel}
\usepackage{amsthm,amssymb,amsmath,amscd,amsfonts,mathrsfs, mathtools}
\usepackage{geometry}
\usepackage{tikz-cd}
\usepackage{xcolor}
\makeatletter
\newcommand*{\rom}[1]{\expandafter\@slowromancap\romannumeral #1@}
\makeatother

\makeatletter
\@addtoreset{equation}{subsection}
\makeatother

\newtheorem{theorem}[equation]{Theorem}
\newtheorem{proposition}[equation]{Proposition}
\newtheorem{lemma}[equation]{Lemma}
\newtheorem{corollary}[equation]{Corollary}

\theoremstyle{definition}
\newtheorem{example}[equation]{Example}
\newtheorem{notation}[equation]{Notation}
\newtheorem{definition}[equation]{Definition}

\theoremstyle{remark}
\newtheorem{remark}[equation]{Remark}

\def \Hom {\operatorname{Hom}}
\def \trdeg {\operatorname{trdeg}}
\def \gr {\operatorname{gr}}
\def \tr {\operatorname{tr}}

\def \Der {\operatorname{Der}}

\def \charr {\operatorname{char}}
\def \dim {\operatorname{dim}}

\def \CT {\operatorname{CT}}

\def \GL {\operatorname{GL}}

\def \res {\operatorname{res}}
\def \Spec {\operatorname{Spec}}

\def \supp {\operatorname{supp}}
\newcommand{\Oc}{\mathcal{O}}
\newcommand{\LL}{\mathcal{L}}

\newcommand{\HH}{\mathbb{H}}

\newcommand{\ZZ}{\mathbb{Z}}

\newcommand{\Z}{\mathbb{Z}}

\newcommand{\Ab}{\mathbb{A}}
\newcommand{\GG}{\mathbb{G}}

\title{Gauss--Manin connection and higher local fields}

\author{Sergey Gorchinskiy and Victor Przyjalkowski}
\address{Steklov Mathematical Institute of Russian Academy of Sciences, Moscow, Russia}
\email{gorchins@mi-ras.ru, victorprz@mi-ras.ru}

\date{}

\begin{document}

\begin{abstract}
We show how Parshin residues of differential forms along branches of complete flags on varieties lead to horizontal maps on Gauss--Manin differential modules associated with top relative de Rham cohomology of function fields. In particular, higher residues provide solutions of the Picard--Fuchs differential equations in the case when the base is one-dimensional. As an application, we obtain a purely algebraic proof of the classical period formula widely used in mirror symmetry, which states that the constant terms series defined by a Laurent polynomial satisfies the associated Picard--Fuchs differential equation.
\end{abstract}

\maketitle

\begin{center}
{\it \small To the blessed memory of our senior friend Alexey Nikolaevich Parshin}
\end{center}

\section{Introduction}

In this paper, we apply higher-dimensional residues to get formal solutions of linear differential equations. Namely, given a morphism of algebraic varieties, we use residues along branches of complete flags to construct a linear map from relative de Rham cohomology to a higher local field. The map is horizontal with respect to the Gauss--Manin connection. For a one-dimensional base, this gives formal solutions of Picard--Fuchs equations and, in particular, the classical period formula for Laurent polynomials.

The latter formula plays an important role in mirror symmetry for Fano varieties. It allows to compare the quantum differential equation of a Fano variety and the Picard--Fuchs differential equation of the mirror Landau--Ginzburg model. For a Laurent polynomial $h$, the classical period formula provides a solution of the associated Picard--Fuchs equation as the formal series $\sum\limits_{i\geqslant0}\CT(h^i)t^i$, which is a period of the pencil defined by $1-th=0$, where $\CT(-)$ denotes the constant term.

This useful fact was known in particular cases since the works of Beukers and coauthors~\cite{Beu83},~\cite{BP84},~\cite{BS85}. It was proved in general by an analytic argument in \cite{Prz07}. The proof uses tubes around cycles and the residue construction for rational integrals, going back to Griffiths \cite{Griffiths}. For related applications of multidimensional residues
to the study of series and integrals, see Tsikh's monograph~\cite{Tsi92}. A different proof was given by Coates, Corti, Galkin, Golyshev, Kasprzyk~\cite{CCGGK}, who realized the period as a specialization of solutions of Gelfand--Kapranov--Zelevinsky hypergeometric systems \cite{GKZ,Sti07}. Algebraic methods for obtaining differential equations satisfied by constant term series include the theory of diagonals developed by Lipshitz~\cite{Lip} and the methods of creative telescoping and Griffiths--Dwork reduction developed by Bostan, Lairez, Salvy~\cite{BLS,BLS2,Lai}. Our approach provides a general algebro-geometric construction of horizontal maps associated with compatible branches of complete flags. As far as we know, a general statement of this kind was not known previously.

\medskip
Here are our main results. Let $k$ be a field of characteristic zero and let $\pi\colon X\to B$ be a dominant morphism of irreducible varieties of dimensions $n$ and $d$ over $k$. Suppose that~$\Phi$ and~$\Psi$ are compatible branches of complete flags on $X$ and $B$, respectively, see Definitions~\ref{def:branchflag} and~\ref{def:morphismofbranches}. %They determine higher local fields $k(X)_\Phi$ and $k(B)_\Psi$ and a continuous embedding $k(B)_\Psi\hookrightarrow k(X)_\Phi$, see Proposition~\ref{prop:completion} and Remark~\ref{rem:embedcompletions}.
Let $H^{n-d}_{dR}\big(k(X)/k(B)\big)$ be the relative de Rham cohomology endowed with its Gauss--Manin connection over $\big(k(B),T_{k(B)}\big)$, see Subsection~\ref{subsec:GM}.

Suppose that the residue field of the point in $\Psi$ is $k$, and choose local parameters $t_1,\ldots,t_d$ for~$\Psi$ on $B$, see Example~\ref{examp:multivalued}(i) and Definition~\ref{def:system_of_local}. %Then we have $k(B)_{\Psi}\simeq k((t_1))\ldots((t_d))$, see Proposition~\ref{prop:completion}.
Put $t^l=t_1^{l_1}\ldots t_d^{l_d}$, $f_i=\pi^*t_i$, and $f^l=f_1^{l_1}\ldots f_d^{l_d}$ for $l=(l_1,\ldots,l_d)\in\Z^d$.

%The natural identification of the top relative de Rham cohomology with a quotient of top rational differential forms on $X$ is recalled in %Remark~\ref{remark:trivialbasecanonical}.

\theoremstyle{plain}
\newtheorem{introresult}{Theorem}
\renewcommand{\theintroresult}{\Alph{introresult}}
\newtheorem{introcorollary}[introresult]{Corollary}

\begin{introresult}[Theorem~\ref{theor:horizontal}, Proposition~\ref{prop:explicitperiod}]\label{intro:horizontal}
The map
$$
\mbox{$H^{n-d}_{dR}\big(k(X)/k(B)\big)\longrightarrow k((t_1))\ldots((t_d))\,,\quad [\alpha]\longmapsto \sum\limits_{l\in\ZZ^d}
\res_{\Phi}(f^{-l}\omega)t^l\,,$}
$$
is a morphism of differential modules over $\big(k(B),T_{k(B)}\big)$, where $\alpha$ is an arbitrary form in~$\Omega^{n-d}_{k(X)}$ and ${\omega=\frac{df_1}{f_1}\wedge\ldots\wedge\frac{df_d}{f_d}\wedge\alpha}$.
\end{introresult}

(Note that we may easily drop the sign in the formula from Proposition~\ref{prop:explicitperiod}.)

Now suppose that $d=1$ so that $\Psi=(b_0\in B)$ for a closed point $b_0\in B$. Let $t$ be a local parameter at $b_0$ on $B$ and let $f=\pi^*t$. Let $\alpha\in\Omega^{n-1}_{k(X)}$ and denote by $D_{[\alpha]}\in k(B)\{\partial_t\}$ the Picard--Fuchs differential operator of the class $[\alpha]\in H^{n-1}_{dR}\big(k(X)/k(B)\big)$, see Definition~\ref{def:PF} and Remark~\ref{rem:dRfinitedim}.

\begin{introresult}[Theorem~\ref{theor:onedim}]\label{intro:pf}
The Laurent series
$$
\mbox{$\varphi(t)=\sum\limits_{i\in\ZZ}
\operatorname{res}_{\Phi}(f^{-i}\omega)t^i\in k((t))$}
$$
satisfies $D_{[\alpha]}(\varphi)=0$, where ${\omega=\frac{df}{f}\wedge\alpha}$. In addition, for a general $b\in B$, we have the equality of rational differential forms on $X_b$
$$
\mbox{$\alpha|_{X_b}=\res_{X/X_b}\big(\frac{\omega}{1-t(b)f^{-1}}\big)$}\,.
$$
\end{introresult}

We obtain an algebraic proof of the classical period formula applying Theorem~\ref{intro:pf} when~$X$ is birational to an $n$-dimensional torus with coordinates $z_1,\ldots,z_n$, the map $\pi$ is given by $f=h^{-1}=\pi^*t$ for a Laurent polynomial $h$ in $z_1,\ldots,z_n$, and $\omega=\frac{dz_1}{z_1}\wedge\ldots\wedge\frac{dz_n}{z_n}$, see Theorem~\ref{thm:Laurentpolyn}. Note that for a standard coordinate complete flag on the affine space, the residue of $f^{-i}\omega$ coincides with $\CT(h^i)$ when $i\geqslant 0$.

\medskip

Let us briefly describe the idea of our construction. Higher local fields were introduced and developed independently by Parshin~\cite{Par1,Par2} and Kato~\cite{Kato1,Kato2}. We consider only higher local fields that are isomorphic to the fields of iterated Laurent series of the form $k'((t_1))\ldots((t_n))$, where $k'$ is a finite extension of $k$, see Definition~\ref{def:higherloc}. Given a branch~$\Phi$ of a complete flag on an irreducible variety $X$, see Definition~\ref{def:branchflag}, one can complete the field of rational functions $k(X)$ along $\Phi$ obtaining a higher local field $k(X)_{\Phi}$, see Proposition~\ref{prop:completion}. Such completions arose in the works of Parshin~\cite{Par2} and Beilinson~\cite{Bei} and have been studied further by Yekutieli~\cite{Yek}, see also the work of Braunling, Groechenig, Wolfson~\cite{BGW}. What seems not to have appeared explicitly before is a certain universal property of the completion, which leads to functoriality with respect to morphisms between branches of complete flags on varieties of possibly different dimensions. The proof of the universal property, particularly the argument with unramified extensions, uses unpublished notes kindly made available to us by D.\,V.\,Osipov.

We use crucially the residue map $\res_E\colon \widetilde{\Omega}^n_E\to k$ on the space of continuous top differential forms of an $n$-dimensional local field $E$, see Definition~\ref{defin:residueinv}. It gives perfect continuous pairings $\widetilde{\Omega}_E^i\times \widetilde{\Omega}^{n-i}_E\to k$, $(\omega,\eta)\mapsto \res_E(\omega\wedge\eta)$, see Remark~\ref{remark:perfectpairing}. For a continuous morphism of higher local fields $\pi^*\colon E\to F$ of dimensions $d$ and $n$, we define a direct image map on continuous differential forms $\pi_*\colon\widetilde\Omega_F^{i}\to\widetilde\Omega_E^{i-(n-d)}$ by dualizing the pull-back map with respect to the residue pairing, see Remark~\ref{remark:perfectpairing} and Proposition~\ref{prop:directimage}. The direct image map has been developed by Lomadze~\cite{Lom} and Yekutieli~\cite{Yek} for continuous morphisms of higher local fields of particular type (for instance, the morphism $k((t_2))\to k((t_1))((t_2))$ is not considered in op.cit.). Besides, the case $n=2$, $d=1$ has been studied by Osipov~\cite{OsiMat}. Note that in all these works the construction of the direct image map was given explicitly in terms of systems of local parameters. Our approach, based on residue duality, is invariant and implies easily its compatibility with various natural structures including de Rham differential, see Proposition~\ref{prop:directimage}. This yields the horizontal map of Proposition~\ref{prop:directimageGM} and thereafter Theorems~\ref{intro:horizontal} and~\ref{intro:pf}.

\medskip

The paper is organized as follows. In Section~\ref{sect:prel}, we recall differential modules, Picard--Fuchs operators, relative differential forms, and the Gauss--Manin connection. Section~\ref{sect:prelloc} reviews iterated Laurent series, continuous differential forms, and higher-dimensional residues. The content of Sections~\ref{sect:prel} and~\ref{sect:prelloc} is standard and is provided for the sake of completeness; it can be easily skipped by an expert. In Section~\ref{sec:compeltion}, we develop branches of flags, iteratively valued fields, and their functorial completion, with particular attention to continuous morphisms between higher local fields of different dimensions. This is a technical core of the paper. Section~5 constructs the direct image map via residue duality and proves its compatibility with the Gauss--Manin connection. Finally, in Section~6, we establish the horizontal map and provide an explicit formula for it in terms of higher residues, specialize to one-dimensional bases, and deduce the classical period formula for Laurent polynomials.

\medskip

We are grateful to D.\,V.\,Osipov for generously sharing his unpublished notes on the completion of iteratively valued fields.

\medskip

We used AI tools solely for spell-checking and suggestions for improving the exposition. All mathematical work was carried out by the authors.

\section{Reminder on relative differential forms and Gauss--Manin connection}\label{sect:prel}

Let us fix a ground field $k$. All algebras are assumed to be unital and commutative (unless stated otherwise). We identify quasi-coherent sheaves on affine schemes with modules over the corresponding algebras of regular functions, and usually we denote them similarly.

\subsection{Differential algebras and modules}\label{subsec:diffalgmod}

Given a $k$-algebra $R$, denote by ${\rm Der}_k(R)$ the $k$-vector space of all $k$-linear derivations on $R$. Note that ${\rm Der}_k(R)$ is both a Lie algebra over~$k$ and an $R$-module.

\begin{definition}
A {\it differential algebra} over $k$ is a pair $(R,D)$, where $R$ is a $k$-algebra and ${D\subset {\rm Der}_k(R)}$ is both a Lie subalgebra over $k$ and an $R$-submodule.
\end{definition}

For example, $\big(R,{\rm Der}_k(R)\big)$ and $(R,0)$ are differential algebras over $k$. Also, $(R,R\cdot\partial)$ is a differential algebra over $k$, where $\partial\in {\rm Der}_k(R)$ and $R\cdot \partial$ denotes the $R$-submodule in ${\rm Der}_k(R)$ generated by $\partial$.

A basic geometric example is $(\Oc_X,T_{X})$, where $X$ is a smooth affine variety over $k$, $\Oc_X$ is the algebra of regular functions on $X$, and~$T_{X}$ is the $\Oc_X$-module of all $k$-linear derivations of $\Oc_X$, i.e., the $\Oc_X$-module of all vector fields on $X$.

If $X$ is irreducible, we have a differential algebra $(K,T_{K})$, where~$K$ is the field of rational functions on $X$ and $T_{K}={\rm Der}_k(K)$ is the $K$-vector space of all rational vector fields on~$X$.

We consider more general differential algebras than just $\big(R,{\rm Der}_k(R)\big)$ as above, because for (higher) local fields we shall use modules of continuous $k$-linear derivations, which are proper submodules of the modules of all $k$-linear derivations (at least when $\charr(k)=0$).

\medskip

In what follows, let $(R,D)$ be a differential algebra over $k$.

\begin{definition}
\hspace{0cm}
\begin{itemize}
\item[(i)]
A {\it differential module} over $(R,D)$ is an $R$-module $M$ with a structure of a $k$-linear representation of the Lie algebra $D$ in~$M$ such that for all ${\partial\in D}$, ${a\in R}$, $m\in M$, we have
$$
(a\partial)(m)=a\partial(m)\,,\quad \partial(am)=\partial(a)m+a\partial(m)\,.
$$
Morphisms of differential modules are morphisms of $R$-modules that commute with the action of~$D$.
\item[(ii)]
Given differential modules $M$ and $N$, a differential module structure on their {\it tensor product} $M\otimes_R N$ is defined by the formula $\partial(m\otimes n)=\partial(m)\otimes n+m\otimes\partial(n)$ for all elements $\partial\in D$, $m\in M$, $n\in N$.
\item[(iii)]
A {\it trivial differential module} over $(R,D)$ is $R$ itself with the natural action of $D$.
%We denote it just by $R$ for simplicity.
\end{itemize}
\end{definition}

For example, if $\charr(k)=0$, then a differential module over the differential algebra $(\Oc_X,T_X)$ as above is the same as a ${\mathcal D}$-module on~$X$.

It is standard that if the $R$-module $D$ is finitely generated and projective, then to define a structure of a differential module over $(R,D)$ on an $R$-module $M$ is equivalent to specifying a flat connection $\nabla\colon M\to \Omega\otimes_R M$, where ${\Omega={\rm Hom}_R(D,R)}$, see, e.g.,~\cite[\S\,3]{GorOv} for details.

\begin{definition}\label{def:strictalgebra}
A {\it strict differential algebra} over $(R,D)$ is an \mbox{$R$-algebra}~$A$ with a structure of a differential module  over $(R,D)$ such that the unit morphism $R\to A$ and the multiplication morphism $A\otimes_R A\to A$ are morphisms of differential modules over $(R,D)$.
\end{definition}

%Equivalently, a strict differential algebra over $(R,D)$ is an $R$-algebra $A$ with an extension of all derivations $\partial\in D$ from $R$ to %$A$ such that for all $r\in R$, $a\in A$, and $\partial\in D$, we have $(r\partial)(a)=r\partial(a)$.

%We can also consider a natural sheafy version of the notions above, thus omitting the condition on $S$ to be affine.

\subsection{Picard--Fuchs differential operator}\label{subsec:PF}

Let $k\subset K$ be a field extension and let ${\partial\colon K\to K}$ be a non-zero $k$-linear derivation. Denote by~$K\{\partial\}$ the algebra of differential operators generated by $\partial$. It consists of finite formal \mbox{$K$-linear} combinations $\sum_{i=0}^na_i\partial^i$, $a_i\in K$, with the commutation rule ${\partial\cdot a=a\cdot\partial+\partial(a)}$.

A differential module over the differential algebra $(K,K\cdot\partial)$ is the same as a left module over $K\{\partial\}$.

\medskip

Let $M$ be a differential module over $(K,K\cdot\partial)$ such that $M$ is finite-dimensional as a \mbox{$K$-vector} space. Let $m\in M$ be an element. Then there is a unique non-zero monic differential
operator ${D_m=\partial^r+a_{r-1}\partial^{r-1}+\ldots+a_1\partial+a_0\in K\{\partial\}}$ of minimal degree~$r$ such that $D_m(m)=0$ in $M$. In other words, $D_m$ is the monic generator of the kernel of the morphism of left $K\{\partial\}$-modules ${K\{\partial\}\to M}$, ${D\mapsto D(m)}$.

\begin{definition}\label{def:PF}
The differential operator $D_m$ will be called a {\it Picard--Fuchs differential operator} associated with an element $m\in M$.
\end{definition}

If $\charr(k)=0$, then any finite-dimensional differential module $M$ over $(K,K\cdot\partial)$ is cyclic, i.e., is generated as a differential module by one element~\cite[\S\,2.1]{vdPS}. Thus, there is an isomorphism of differential modules $K\{\partial\}/K\{\partial\}D_m\simeq M$, where~$D_m$ is the Picard--Fuchs differential operator associated with a generator~$m$ of $M$. Note that the degree of~$D_m$ equals~$\dim_K(M)$. In particular, the degree of $D_m$ does not depend on a generator~$m$, while the operator~$D_m$ itself does.

\begin{remark}\label{rmk:solutionofdiffeq}
Given a strict differential algebra $A$ over $(K,K\cdot \partial)$, an element $m\in M$, and a morphism $\gamma\colon M\to A$ of differential modules over $(K,K\cdot\partial)$. Since~$\gamma$ is a morphism of left \mbox{$K\{\partial\}$-modules}, there are equalities in~$A$
$$
D_m\big(\gamma(m)\big)=\gamma\big(D_m(m)\big)=0\,.
$$
In other words, the image of $m$ under $\gamma$ is a solution in $A$ of the linear differential equation ${D_m(-)=0}$ defined by the Picard--Fuchs differential operator~$D_m$ associated with~$m$.
\end{remark}

\subsection{Relative differential forms}\label{subsec:relforms}

For the rest of the section let $\pi\colon X\to B$ be a smooth morphism of equidimensional smooth affine varieties over~$k$. Put $n=\dim(X)$ and ${d=\dim(B)}$.

Denote by $\Omega^1_X$ and $\Omega^1_B$ the modules of differential $1$-forms over $k$ on $X$ and $B$, respectively (and similar notation for other varieties). An {\it $\Oc_X$-module of relative differential forms} $\Omega^1_{X/B}$ is defined by the exact sequence of $\Oc_X$-modules
\begin{equation}\label{eq:relforms}
0\longrightarrow \pi^*\Omega^1_B\longrightarrow \Omega^1_X\longrightarrow \Omega^1_{X/B}\longrightarrow 0\,,
\end{equation}
where the first map is induced by the pull-back of differential forms. The wedge powers $\Omega^i_X=\Lambda_{\Oc_X}^i\Omega^1_X$, $\Omega^i_{X/B}=\Lambda_{\Oc_X}^i\Omega^1_{X/B}$, where $i\geqslant 0$, form the {\it de Rham complex}~$\Omega^{\bullet}_X$ and the {\it relative de Rham complex} $\Omega^{\bullet}_{X/B}$, respectively.

%(When $X$ and~$B$ are not necessarily affine, one defines
%$H^i_{dR}(X/B)=R^i\pi_*\Omega^{\bullet}_{X/B}$, which are quasi-coherent sheaves on $B$~\cite[(2.0)]{Katz}.)

\begin{example}\label{ex:relativeformscoord}
Let $B=\Ab^d$ with coordinates $t_1,\ldots,t_d$, let $X=\Ab^{n}$ with coordinates $t_1,\ldots,t_d,x_1,\ldots,x_{n-d}$, and let $\pi\colon X\to B$ be the projection to the first $d$ coordinates. Then~$\Omega^{i}_{X/B}$ consists of forms of type ${\sum f_{p_1\ldots p_i}(t,x)dx_{p_1}\wedge\ldots\wedge dx_{p_i}}$, where ${1\leqslant p_1<\ldots<p_i\leqslant {n-d}}$. Thus, one can say informally that forms in $\Omega^i_{X/B}$ are forms on $X$ with ``$dt$'s being erased''.
\end{example}

The {\it relative de Rham cohomology groups} are defined by the formula
$$
H^i_{dR}(X/B)=H^i(\Omega^{\bullet}_{X/B})\,,\quad i\geqslant 0\,.
$$
Since the differential in~$\Omega^{\bullet}_{X/B}$ is \mbox{$\Oc_B$-linear}, $H^i_{dR}(X/B)$ are naturally \mbox{$\Oc_B$-modules}.

\begin{remark}\label{rem:restrrelforms}
Given a closed point $b\in B$, let us denote by $X_b$ the fiber of $\pi$ over $b$ and by~$k(b)$ the residue field of $b$. The restriction maps $\Omega^i_X\to\Omega^i_{X_b}$ induce the restriction maps
$$
\Omega^i_{X/B}\longrightarrow \Omega^i_{X_b/k(b)}\,,\quad H^i_{dR}(X/B)\longrightarrow H^i_{dR}(X_b/k(b))\,,\quad i\geqslant 0\,.
$$
\end{remark}

\medskip

We will use the following explicit description of top relative differential forms and top relative de Rham cohomology in terms of top differential forms on $X$.

\begin{lemma}\label{eq:tensrelforms}
There is a natural isomorphism of $\Oc_X$-modules
$$
\Omega^d_B\otimes_{\Oc_B}\Omega^{n-d}_{X/B}\stackrel{\sim}\longrightarrow \Omega^{n}_X\,,\quad \eta\otimes[\alpha]\longmapsto \pi^*\eta\wedge\alpha\,,
$$
where $\eta\in \Omega^d_B$, $\alpha\in\Omega^{n-d}_{X}$, $[\alpha]\in\Omega^{n-d}_{X/B}$ denotes the image of $\alpha$ under the map ${\Omega^{n-d}_X\to \Omega^{n-d}_{X/B}}$, and $\pi^*\eta\in \Omega^d_X$ is the usual pull-back of the differential form~$\eta$.
\end{lemma}
\begin{proof}
Take determinants of vector bundles on $X$ in the exact sequence~\eqref{eq:relforms} and use that for any \mbox{$\Oc_B$-module} $M$ and any $\Oc_X$-module $N$, there is a natural isomorphism of $\Oc_X$-modules $\pi^*M\otimes_{\Oc_X}N\simeq M\otimes_{\Oc_B}N$.
\end{proof}

\begin{remark}\label{rmk:toprelative}
There is a natural surjective morphism of \mbox{$\Oc_B$-modules} ${\Omega^{n-d}_{X/B}\to H^{n-d}_{dR}(X/B)}$, because $\Omega^i_{X/B}=0$ for $i> n-d$.
\end{remark}

\begin{lemma}\label{lem:reldR}
There is a natural isomorphism of $\Oc_B$-modules
$$
{\Omega^d_B\otimes_{\Oc_B}H^{n-d}_{dR}(X/B)\stackrel{\sim}\longrightarrow \Omega^n_X/\big(\pi^*\Omega_B^{d}\wedge d\,\Omega^{n-d-1}_X\big)}\,,\quad \eta\otimes [\alpha]\longmapsto [\pi^*\eta\wedge\alpha]\,,
$$
where $\eta\in \Omega^d_B$, $\alpha\in \Omega^{n-d}_X$, $[\alpha]\in H^{n-d}_{dR}(X/B)$ denotes the image of $\alpha$ under the composition
$$
\Omega^{n-d}_X\longrightarrow\Omega^{n-d}_{X/B}\longrightarrow H^{n-d}_{dR}(X/B)\,,
$$
and $[\pi^*\eta\wedge\alpha]$ denotes the class in the quotient $\Omega^n_X/\big(\pi^*\Omega_B^{d}\wedge d\,\Omega^{n-d-1}_X\big)$ of ${\pi^*\eta\wedge\alpha\in\Omega^n_X}$.
\end{lemma}
\begin{proof}
Combining Remark~\ref{rmk:toprelative} and the fact that the natural morphism $\Omega^{n-d-1}_X\to \Omega^{n-d-1}_{X/B}$ of \mbox{$\Oc_X$-modules} is surjective, we obtain that $H^{n-d}_{dR}(X/B)$ is the cokernel of the composition
$$
\Omega^{n-d-1}_X\longrightarrow \Omega^{n-d-1}_{X/B}\longrightarrow \Omega^{n-d}_{X/B}\,,
$$
where the second map is the de Rham differential. Take the tensor product over~$\Oc_B$ of $\Omega^d_B$ and this composition and then compose with isomorphism from Lemma~\ref{eq:tensrelforms}. We obtain an isomorphism between $\Omega^d_B\otimes_{\Oc_B}H^{n-d}_{dR}(X/B)$ and the cokernel of the morphism of $\Oc_B$-modules
${\Omega^d_B\otimes_{\Oc_B}\Omega^{n-d-1}_X\to\Omega^n_X}$ that sends $\eta\otimes\beta$ to~$\pi^*\eta\wedge d \beta\in \Omega^n_X$, where $\eta\in\Omega^d_B$, $\beta\in\Omega^{n-d-1}_X$. This gives the needed isomorphism.
\end{proof}

\begin{remark}\label{remark:trivialbasecanonical}
Suppose that $\Omega^d_B$ is a free rank one $\Oc_B$-module and choose a generator $\eta\in \Omega^d_B$.
\begin{itemize}
\item[(i)]
By Lemma~\ref{eq:tensrelforms}, the trivialization of $\Omega^d_B$ induces the isomorphism of \mbox{$\Oc_X$-modules}
$$
\Omega^{n-d}_{X/B}\stackrel{\sim}\longrightarrow \Omega^{n}_X\,,\quad [\alpha]\longmapsto \pi^*\eta\wedge\alpha\,.
$$
It is natural to denote the inverse map as $\omega\mapsto (\pi^*\eta)^{-1}\omega$, where $\omega\in \Omega^n_X$.
\item[(ii)]
By Lemma~\ref{lem:reldR}, we have the isomorphism of \mbox{$\Oc_B$-modules}
$$
H^{n-d}_{dR}(X/B)\stackrel{\sim}\longrightarrow\Omega^n_X/\big(\pi^*\eta\wedge d\,\Omega^{n-d-1}_X\big) \,,\quad [\alpha]\longmapsto [\pi^*\eta\wedge\alpha]\,.
$$
\end{itemize}
\end{remark}

\subsection{The case of a one-dimensional base}\label{subsection:onedimensionalbase}

Suppose that $d=1$. Suppose that ${t\in \Oc_B}$ is such that $dt$ is a generator of $\Omega^1_B$ or, equivalently, $dt$ vanishes nowhere on~$B$. Put ${f=\pi^*t\in \Oc_X}$. The condition on $\pi$ to be smooth is equivalent to the condition on $df$ to vanish nowhere on~$X$. By Remark~\ref{remark:trivialbasecanonical}(i) with $\eta=dt$ and $\pi^*\eta=df$, we have the isomorphism of $\Oc_X$-modules
$$
\Omega^{n-1}_{X/B}\stackrel{\sim}\longrightarrow\Omega^n_X\,,\quad [\alpha]\longmapsto df\wedge\alpha\,,
$$
where $\alpha\in\Omega^{n-1}_X$. %The inverse map is denoted as $\omega\mapsto (df)^{-1}\omega$, where $\omega\in\Omega^n_X$.
Further, we have the isomorphism of \mbox{$\Oc_B$-modules}
$$
H^{n-1}_{dR}(X/B)\stackrel{\sim}\longrightarrow\Omega^n_X/\big(df\wedge d\,\Omega^{n-2}_X\big)\,,\quad [\alpha]\longmapsto [df\wedge\alpha]\,.
$$

\medskip

Let now $b\in B$ be a closed point and suppose that $t(b)=0$. Since $dt$ vanishes nowhere on~$B$ and, in particular, at $b$, the extension of fields $k\subset k(b)$ is separable, the fiber $X_b$ is a smooth variety over $k$, and there is an isomorphism $\Omega^i_{X_b}\stackrel{\sim}\longrightarrow \Omega^i_{X_b/k(b)}$. By Remark~\ref{rem:restrrelforms}, we have the restriction map ${\Omega^i_{X/B}\to \Omega^i_{X_b}}$, ${\xi\mapsto \xi|_{X_b}}$.

Recall that the adjunction formula $\Omega^n_X(X_b)|_{X_b}\simeq \Omega^{n-1}_{X_b}$ provides a canonical residue map
$$
\res_{X/X_b}\;:\;\Omega^n_X(X_b)\longrightarrow \Omega^{n-1}_{X_b}\,.
$$
Note that $f=0$ is an equation for the divisor $X_b\subset X$ in a Zariski neighborhood of $X_b$.

%Given a projective rank one module $L$ over a ring, denote its dual module by $L^{-1}=L^{\vee}$.
%Given an element $l\in L$, denote by $l^{-1}$ the element of $L^{-1}$ defined uniquely by the condition $\langle l,l^{-1}\rangle=1$.
%Lemma~\ref{eq:tensrelforms} induces the isomorphism of $\Oc_X$-modules:
%\begin{equation}\label{eq:tensrelforms2}
%\Omega^{n-d}_{X/B}\stackrel{\sim}\longrightarrow (\Omega^d_B)^{-1}\otimes_{\Oc_B}\Omega^{n}_X\,.
%\end{equation}

%The next lemma and its corollary will be needed for the application in~???? of the main results to morphisms given by Laurent polynomials. It %claims that the restriction to fibers of the relative differential form associated by isomorphism~\eqref{} with a

\begin{lemma}\label{lem:restrreldR}
Suppose that $dt$ is a generator of $\Omega^1_B$ and $t(b)=0$ for a closed point $b\in B$. Put $f=\pi^*t$. Then for any differential form $\omega\in\Omega^n_X$, there is an equality in $\Omega^{n-1}_{X_b}$
$$
\big((df)^{-1}\omega\big)|_{X_b}=\res_{X/X_b}(f^{-1}\omega)\,,
$$
see the notation $(df)^{-1}$ in Remark~\ref{remark:trivialbasecanonical}(i) with $\pi^*\eta=df$.
\end{lemma}
\begin{proof}
By construction, the left hand side is equal to the restriction $\alpha|_{X_b}$ to $X_b$ of a differential form $\alpha\in\Omega^{n-1}_X$ on $X$ that satisfies $df\wedge\alpha=\omega\in\Omega^n_X$. At the same time, the right hand side is the residue to $X_b$ of the differential form $\frac{df}{f}\wedge\alpha$. Since $f=0$ is an equation for the divisor ${X_b\subset X}$ in a Zariski neighborhood of $X_b$, the standard residue formula gives ${\res_{X/X_b}\big(\frac{df}{f}\wedge\alpha\big)=\alpha|_{X_b}}$.
\end{proof}

\begin{corollary}\label{cor:onedimresidue}
Suppose that $dt$ is a generator of $\Omega^1_B$ and $t\in\Oc^*_B$; equivalently, $t$ vanishes nowhere on~$B$. Put $f=\pi^*t$. Then for any $k$-point $b\in B(k)$ and any differential form $\omega\in\Omega^n_X$, there is an equality in $\Omega^{n-1}_{X_b}$
$$
\big((df/f)^{-1}\omega\big)\big|_{X_b}=\res_{X/X_b}\Big(\frac{\omega}{1-t(b)f^{-1}}\Big)\,.
$$
\end{corollary}
\begin{proof}
Since the restriction of the function $f=\pi^*t$ to $X_b$ equals identically $t(b)$ and ${df=d(f-t(b))}$, we have the equalities in $\Omega^{n-1}_{X_b}$
$$
\big((df/f)^{-1}\omega\big)\big|_{X_b}=t(b)\big((df)^{-1}\omega\big)\big|_{X_b}=t(b)\big(\big(d(f-t(b))\big)^{-1}\omega\big)\big|_{X_b}\,.
$$
By Lemma~\ref{lem:restrreldR} applied to $t-t(b)$ instead of $t$, the latter is equal to
$$
t(b)\res_{X/X_b}\Big(\frac{\omega}{f-t(b)}\Big)=\res_{X/X_b}\Big(\frac{f\omega}{f-t(b)}\Big)=\res_{X/X_b}\Big(\frac{\omega}{1-t(b) f^{-1}}\Big)\,.
$$
This gives the assertion of the corollary.
\end{proof}

\subsection{Gauss--Manin connection}\label{subsec:GM}

For any~$i\geqslant 0$, the $\Oc_B$-module $H^i_{dR}(X/B)$ has a canonical structure of a differential module over $(\Oc_B,T_{B})$, which is called a Gauss--Manin connection. This is defined as follows according to the algebraic approach of~\cite{KO}.%~\cite[(3.2)]{Katz}.

\medskip

For each $i\geqslant 0$, let~$F^p\Omega^i_X$ be the image of the map $\Omega^p_B\otimes_{\Oc_B} \Omega^{i-p}_X\to\Omega^i_X$, ${\eta\otimes\alpha\mapsto \pi^*\eta\wedge\alpha}$. Informally, the filtration $F^p\Omega^i_X$ on $\Omega^i_X$ is defined by ``how many differentials are from~$\pi^*\Omega^1_B$''. Note that $F^p\Omega^i_X$ are vector subbundles in $\Omega^i_X$ and there are canonical isomorphisms $$
\gr^p_F\Omega_X^i\simeq \Omega^p_B\otimes_{\Oc_B}\Omega^{i-p}_{X/B}\,,
$$
where $p\geqslant 0$.

%This defines a decreasing filtration $F^p\Omega^{\bullet}_X$, $p\geqslant 0$, on the complex~$\Omega^{\bullet}_X$ with %${\gr^p_F\Omega_X^{\bullet}\simeq \Omega^p_B\otimes_{\Oc_B}\Omega^{\bullet-p}_{X/B}}$. We will use natural isomorphisms %${H^i(\Omega^p_{B}\otimes_{\Oc_B}\Omega^{\bullet}_{X/B})\simeq \Omega^p_{B}\otimes_{\Oc_B}H^i_{dR}(X/B)}$.

%A {\it Gauss--Manin connection}
%$${\nabla\;:\; H^i_{dR}(X/B)\longrightarrow \Omega^1_B\otimes_{\Oc_B} H^i_{dR}(X/B)}
%$$
%is the differential ${d_1\colon E_1^{0,i}\to E_1^{1,i}}$ on the first page ${E^{p,i}_1\simeq \Omega^p_B\otimes_{\Oc_B}H^i_{dR}(X/B)}$ of the %spectral sequence associated with the filtration $F^p\Omega^{\bullet}_X$, $p\geqslant 0$, on the complex $\Omega^{\bullet}_X$.

%(When $X$ and~$B$ are not necessarily affine, one considers the spectral sequence associated with the filtration $R\pi_*F^p\Omega^{\bullet}_X$, %$p\geqslant 0$, on the complex~$R\pi_*\Omega^{\bullet}_X$ of sheaves on $B$.)

Elements in $H^i_{dR}(X/B)$ are given by classes $[\alpha]$ of differential forms $\alpha\in\Omega^{i}_X$ such that ${d\alpha\in F^1\Omega^{i+1}_X={\rm Ker}(\Omega^{i+1}_X\to \Omega^{i+1}_{X/B})}$. A {\it Gauss--Manin connection} is defined by the formula
$$
H^i_{dR}(X/B)\longrightarrow \Omega^1_B\otimes_{\Oc_B} H^i_{dR}(X/B)\,,\quad [\alpha]\longmapsto [\lambda(d\alpha)]\,,
$$
where
$$
\lambda\;:\; F^1\Omega^{i+1}_X\longrightarrow \gr^1_F\Omega^{i+1}_X\simeq \Omega^1_{B}\otimes_{\Oc_B}\Omega^i_{X/B}
$$
is the natural projection.

\medskip

In terms of the action of derivations, or vector fields, the Gauss--Manin connection can be described as follows. For any ${i\geqslant 0}$, a vector field $\delta\in T_X$ defines an $\Oc_X$-linear map ${\iota_{\delta}\colon \Omega^i_X\to \Omega^{i-1}_X}$ that is the dual of the \mbox{$\Oc_X$-linear} map ${\Lambda^{i-1}_{\Oc_X}T_X\to \Lambda^{i}_{\Oc_X}T_X}$, ${\tau\mapsto \delta\wedge\tau}$. By definition, we put $\Omega_X^{j}=0$ for $j<0$. A~{\it Lie derivative} is defined by the formula
$$
L_{\delta}\;:\;\Omega^i_X\longrightarrow \Omega^i_X\,,\quad \alpha\longmapsto \iota_{\delta}(d\alpha)+d(\iota_{\delta}\alpha)\,,
$$
where $\alpha\in \Omega^i_X$.

Let ${\alpha\in\Omega^{i}_X}$ be a differential form such that ${d\alpha\in F^1\Omega^{i+1}_X={\rm Ker}(\Omega^{i+1}_X\to \Omega^{i+1}_{X/B})}$, whence we have the class $[\alpha]\in H^i_{dR}(X/B)$. Given a vector field $\partial\in T_{B}$, let ${\delta\in T_X}$ be any vector field that satisfies $(d\pi)(\delta)=1\otimes\partial$, where
$$
d\pi\;:\; T_X\longrightarrow \pi^*T_B=\Oc_X\otimes_{\Oc_B}T_B
$$
is the natural surjection. Then the Gauss--Manin connection defines the element ${\partial[\alpha]\in H^i_{dR}(X/B)}$ by the formula
\begin{equation}\label{eq:GMconn}
\partial[\alpha]=[\iota_{\delta}(d\alpha)]=[L_{\delta}(\alpha)]\,.
\end{equation}

\medskip

\begin{example}\label{ex:GNexplicit}
Under assumptions and notation of Example~\ref{ex:relativeformscoord}, a closed relative differential form in~$\Omega^i_{X/B}$ of type ${\sum f_{p_1\ldots p_i}(t,x)dx_{p_1}\wedge\ldots\wedge dx_{p_i}}$ is sent by a derivation $\partial_{t_q}\in T_B$, $1\leqslant q\leqslant d$, to ${\sum \partial_{t_q}f_{p_1\ldots p_i}(t,x)dx_{p_1}\wedge\ldots\wedge dx_{p_i}}$.
\end{example}

\medskip

Recall that under assumptions and notation of Remark~\ref{remark:trivialbasecanonical}(ii), we have the isomorphism ${H^{n-d}_{dR}(X/B)\stackrel{\sim}\longrightarrow\Omega^n_X/(\pi^*\eta\wedge d\,\Omega^{n-d-1}_X)}$ for top relative de Rham cohomology. Let us describe the arising Gauss--Manin connection on the right hand side.

\begin{lemma}\label{lem:GMonedimensional}
Under assumptions and notation of Remark~\ref{remark:trivialbasecanonical}, for all $\partial\in T_B$ and ${\omega\in\Omega^n_X}$, we have
$$
\partial[\omega]=(-1)^{d+1}[\pi^*(\iota_{\partial}\eta)\wedge d\alpha]\,,
$$
where $\alpha\in \Omega^{n-d}_X$ is such that ${\pi^*\eta\wedge\alpha=\omega}$ and brackets denote taking the class in the quotient ${\Omega^n_X/(\pi^*\eta\wedge d\,\Omega^{n-d-1}_X)}$.
\end{lemma}
\begin{proof}
By Remark~\ref{remark:trivialbasecanonical}(ii), the isomorphism ${\Omega^n_X/(\pi^*\eta\wedge d\,\Omega^{n-d-1}_X)\simeq H^{n-d}_{dR}(X/B)}$ sends the class~$[\omega]$ to the class $[\alpha]$.

Let ${\delta\in T_X}$ be such that $(d\pi)(\delta)=1\otimes\partial$. By formula~\eqref{eq:GMconn}, we have the equality $\partial[\alpha]=[\iota_{\delta}(d\alpha)]$ of classes in $H^{n-d}_{dR}(X/B)$. Thus, $\partial[\omega]$ is equal to the class of $\pi^*\eta\wedge \iota_{\delta}(d\alpha)$ in $\Omega^n_X/(\pi^*\eta\wedge d\,\Omega^{n-d-1}_X)$.

Let us compare the latter with the right hand side of the formula in the lemma. Since $\Omega^{n+1}_X=0$, we have ${\pi^*\eta\wedge d\alpha=0}$. Therefore, there are equalities in $\Omega^n_X$
$$
0=\iota_{\delta}(\pi^*\eta\wedge d\alpha)=\iota_{\delta}(\pi^*\eta)\wedge d\alpha+(-1)^{d}\pi^*\eta\wedge \iota_{\delta}(d\alpha)=
$$
$$
=\pi^*(\iota_{\partial}\eta)\wedge d\alpha+(-1)^{d}\pi^*\eta\wedge \iota_{\delta}(d\alpha)\,.
$$
This proves the lemma.
\end{proof}

\begin{corollary}\label{cor:GMonedim}
Suppose that $d=1$ and $t\in \Oc_B$ is such that $dt$ is a generator of $\Omega^1_B$, cf.~Subsection~\ref{subsection:onedimensionalbase}. Let $\partial_t\in T_B$ be dual to $dt$ and put $f=\pi^*t\in \Oc_X$. Then for any element $\omega\in\Omega^n_X$, there is an equality ${\partial_t[\omega]=[d\alpha]}$ in ${\Omega^n_X/(df\wedge d\,\Omega^{n-2}_X)\simeq H_{dR}^{n-1}(X/B)}$, where $\alpha\in \Omega^{n-1}_X$ is such that ${df\wedge\alpha=\omega}$.
\end{corollary}

\medskip

Note that the same applies after we pass to generic points whenever $B$ and $X$ are irreducible. Namely, let~$K$ and~$L$ be the fields of rational functions on $B$ and~$X$, respectively. Then $H^i_{dR}(L/K)$ has a natural structure of a differential module over $(K,T_K)$, or, equivalently, there is a canonical flat connection ${H^i_{dR}(L/K)\to  \Omega^1_K\otimes_K H^i_{dR}(L/K)}$. Here, as in Subsection~\ref{subsec:diffalgmod}, we put $T_K={\rm Der}_k(K)$ and $\Omega^1_K=T_K^{\vee}$.

\begin{remark}\label{rem:dRfinitedim}
If $\charr(k)=0$, then in the notation above $H^{i}_{dR}(L/K)$ is a union of its finite-dimensional differential submodules over $(K,T_K)$. Indeed, given a representative $\omega\in \Omega^i_{L}$ of a class in $H^{i}_{dR}(L/K)$, there exists a non-empty smooth affine open subset $U\subset X_K$ such that $\omega\in\Omega^i_{U}$, where $X_K$ denotes the generic fiber of $\pi\colon X\to B$. Then the class $[\omega]\in H^i_{dR}(L/K)$ is in the image of the map $H^i_{dR}(U/K)\to H^i_{dR}(L/K)$ whose domain is a finite-dimensional $K$-vector space, because the characteristic is zero. In addition, the Gauss--Manin connection on~$H^i_{dR}(U/K)$ defines a differential module structure over $(K,T_K)$ on it and the map above is a morphism of differential modules over $(K,T_K)$. Hence, $[\omega]$ is contained in a finite-dimensional differential submodule in $H^i_{dR}(L/K)$.
\end{remark}

\medskip

Let us consider the classical example of the Legendre family of elliptic curves~\cite[\S\,2.10]{Cle}.

\begin{example}\label{ex:Legendre}
Suppose that $\charr(k)=0$. Let $B=\Ab^1\smallsetminus\{0,1\}$ with coordinate $t$, let $X=\{y^2=x(x-1)(x-t)\}$ be a surface in $B\times\Ab^2$ with coordinates $(t,x,y)$, and let $\pi\colon X\to B$ be the projection to the first coordinate. Then $K=k(B)\simeq k(t)$, $L=k(X)$ and the relative de Rham complex $\Omega^{\bullet}_{L/K}$ is~${L\stackrel{d}\to \Omega^1_{L/K}}$.

Consider the class $[\alpha]\in \Omega^1_{L/K}/dL= H^{1}_{dR}(L/K)$ of the form ${\alpha=y^{-1}dx\in \Omega^1_L}$. We have ${d\alpha=-y^{-2}dy\wedge dx\in\Omega^2_L}$. The relation ${2ydy=-x(x-1)dt+\varphi dx}$ in $\Omega^1_L$, where $\varphi\in \Oc_L$, implies that ${d\alpha=\frac{1}{2}(x-t)^{-1}y^{-1}dt\wedge dx\in\Omega^2_L}$. Therefore, we have
$$
\partial_t[\alpha]=[\iota_{\partial_t}(d\alpha)]=[\mbox{$\frac{1}{2}(x-t)^{-1}y^{-1}dx$}]\in H^1_{dR}(L/K)\,.
$$
Similarly, $\partial^2_t[\alpha]=[\frac{3}{4}(x-t)^{-2}y^{-1}dx]$.

It turns out that $[\alpha]\in H^1_{dR}(L/K)$ belongs to a two-dimensional differential submodule in~$H^1_{dR}(L/K)$ over~$(K,T_K)$. Indeed, one can check that there is an equality in $\Omega^1_{L/K}$
$$
\mbox{$d\big(y(x-t)^{-2}\big)=-\frac{1}{2}\big(3t(t-1)+(4t-2)(x-t)+(x-t)^2\big)(x-t)^{-2}y^{-1}dx$}\,.
$$
This implies that
$$
t(t-1)\partial^2_t[\alpha]+(2t-1)\partial_t[\alpha]+\mbox{$\frac{1}{4}$}[\alpha]=0
$$
in $H^1_{dR}(L/K)$. It is not hard to show that the classes $[\alpha]$ and $\partial_t[\alpha]$ in $H^1_{dR}(L/K)$ are linearly independent over~$K$ (one should use that on the generic fiber of $\pi$ the differential form $[\alpha]$ is regular and the only pole of $\partial_t[\alpha]$ is a second order pole at the point $(t,0)$; one also uses here that $\charr(k)=0$). We see that the Picard--Fuchs differential operator $D_{[\alpha]}\in K\{\partial_t\}$ of $[\alpha]\in H^1_{dR}(L/K)$ is equal to $D_{[\alpha]}=\partial^2_t+\frac{2t-1}{t(t-1)}\partial_t+\frac{1}{4t(t-1)}$.
\end{example}

\section{Reminder on higher local fields}\label{sect:prelloc}

\subsection{Iterated Laurent series}\label{subsec:iterLaurent}

For background on the material in this section, see~\cite{Osi},~\cite{Mor},~\cite{GOSbMath},~\cite{GOUMN}.

Denote by $k[[t]]$ the ring of power series $\sum\limits_{0\leqslant l\in\Z} a_lt^l$, where $a_l\in k$.

\begin{definition}
The {\it field of Laurent series} over $k$ is defined as follows:
$$
{\LL(k)=k((t))=k[[t]][t^{-1}]}\,.
$$
\end{definition}

Clearly, $k((t))$ consists of series of type $\sum\limits_{m\leqslant l\in\ZZ} a_lt^l$, where $m\in \ZZ$, $a_l\in k$.

\begin{definition}
Given an integer $n\geqslant 1$, the field of {\it $n$-iterated Laurent series} over $k$ is defined as follows:
$$
{\LL^n(k)=\LL\big(\LL^{n-1}(k)\big)= k((t_1))((t_2))\ldots((t_n))}\,.
$$
\end{definition}

By definition, we also put $\LL^0(k)=k$.

For ${l=(l_1,\ldots,l_n)\in\ZZ^n}$, put $t^l=t_1^{l_1}\ldots t_n^{l_n}$. The field $\LL^n(k)$ consists of series of the form $f=\sum\limits_{l\in\ZZ^n} a_lt^l$, $a_l\in k$, such that their support $\supp(f)\subset \ZZ^n$ satisfies a certain explicit condition, see, e.g.,~\cite[\S\,2]{GO}. The condition, as well as the field of iterated Laurent series itself, depends on the order on variables $t_1,\ldots,t_n$.
\begin{example}\label{ex:L2}
Let $\Lambda$ be the set of pairs $\lambda=(m,\mu)$, where $m\in\ZZ$ is an integer and $\mu\colon \Z_{\geqslant m}\to \Z$ is a function. Given $\lambda\in\Lambda$, put
$$
\ZZ^2_{\lambda}=\big\{(l_1,l_2)\in \ZZ^2\;\mid\; l_2\geqslant m,\,\,l_1\geqslant \mu(l_2)\big\}\,.
$$
Then $\LL^2(k)$ consists of all series $f=\sum\limits_{l\in\ZZ^2}a_lt^l$ such that $\supp(f)\subset \Z^2_{\lambda}$ for some $\lambda\in\Lambda$.
\end{example}

\begin{example}
We have a decomposition
$$
\mbox{$(t_1-t_2)^{-1}=\sum\limits_{l\geqslant 0}t_1^{-l-1}\,t_2^l\in k((t_1))((t_2))$}\,,
$$
while ${\sum\limits_{l\geqslant 0}t_1^{-l-1}\,t_2^l\notin k((t_2))((t_1))}$. At the same time, we have a decomposition
$$
\mbox{$(t_1-t_2)^{-1}=-\sum\limits_{l\geqslant 0}t_2^{-l-1}\,t_1^l\in k((t_2))((t_1))$}\,,
$$
while ${-\sum\limits_{l\geqslant 0}t_2^{-l-1}\,t_1^l\notin k((t_1))((t_2))}$.
\end{example}

\medskip

Recall that a {\it linear topological commutative group} is a topological commutative group such that there is a base of topology given by translations of open subgroups. Let $F$ be a field with topology such that it is a linear topological group with respect to the additive group law. Define a topology on $F[[t]]=\prod\limits_{0\leqslant l\in\ZZ} F t^l$ as on the (infinite) product of linear topological additive groups (this coincides with the topology on the product of topological groups or spaces). Further, define a topology on ${\LL(F)=F((t))=\bigcup\limits_{m\in\ZZ}t^m F[[t]]}$ as on the union of linear topological abelian groups (this differs from the topology on the union of topological groups or spaces). Explicitly, the topology on $\LL(F)$ is given by the base of open additive subgroups of type $\bigoplus\limits_{l<m}U_lt^l\oplus\prod\limits_{l\geqslant m}Ft^l$, where $m\in\Z$ and $U_l$, $l<m$, is a collection of open additive subgroups in $F$.

Now, consider a discrete topology on $k$ and define inductively a topology on ${\LL^n(k)=\LL\big(\LL^{n-1}(k)\big)}$ using the construction above. There is an explicit description of the base of open additive subgroups in~$\LL^n(k)$, see, e.g.,~\cite[\S\,2]{GO}. Actually, these subgroups are $k$-subspaces and~$\LL^n(k)$ is a linear topological $k$-vector space.

\begin{example}\label{ex:L2top}
\hspace{0cm}
\begin{itemize}
\item[(i)]
The topology on $\LL(k)=k((t))$ is given by the base of open additive subgroups of type $t^mk[[t]]$, where $m\in\Z$.
\item[(ii)]
The topology on $\LL^2(k)=k((t_1))((t_2))$ is given by the base of open additive subgroups of type~$U_{\lambda}$, where $\lambda\in\Lambda$ is as in Example~\ref{ex:L2} and $U_{\lambda}$ consists of all iterated Laurent series $f\in\LL^2(k)$ such that $\supp(f)$ lies in the complement to $-\Z^2_{\lambda}$ in $\Z^2$.
\end{itemize}
\end{example}

\medskip

One has that $\LL^n(k)$ is a complete linear topological group~\cite[Rem.\,3.4]{GOSbMath}. Note that the multiplication map $\LL^n(k)\times\LL^n(k)\to \LL^n(k)$, $(f,g)\mapsto fg$, is not continuous when $n\geqslant 2$. Nevertheless, for any fixed element ${f\in \LL^n(k)}$, the map $\LL^n(k)\to \LL^n(k)$, $g\mapsto fg$, is still continuous~\cite[Lem.\,3.5(i)]{GOSbMath}.

\begin{definition}\label{def:higherloc}
By an {\it $n$-dimensional local field over~$k$} (or just a {\it higher local field over $k$}), we mean a field $E$ over $k$ with a topology on $E$ such that there is an isomorphism $E\simeq \LL^n(k')$ of both $k$-algebras and topological spaces, where $k\subset k'$ is a finite extension of fields. Given higher local fields~$E$ and~$F$ over $k$, denote by $\Hom^c_k(E,F)$ the set of all continuous morphisms of $k$-algebras from~$E$ to~$F$.
\end{definition}

We consider a finite extension $k'$ of $k$ in Definition~\ref{def:higherloc}, because closed points on varieties over $k$ may have residue fields that are non-trivial extensions of $k$, cf. Proposition~\ref{prop:completion}.

Clearly, higher local fields over $k$ form a category. Note that the subfield $k'\subset E$ in Definition~\ref{def:higherloc} is uniquely defined, being the algebraic closure of $k$ in $E$. Indeed, it is a standard fact that any field $F$ is algebraically closed in the field $\LL(F)$, since after subtracting a constant term one reduces transcendence to the case of Laurent series with non-zero $t$-adic valuation, in which case one proceeds by looking at valuations.

There is a canonical isomorphism of $k'$-algebras
\begin{equation}\label{eq:isomhighrlocalextscal}
k'\otimes_k\LL^n(k)\stackrel{\sim}\longrightarrow\LL^n(k')\,,\quad c\otimes f\longmapsto cf\,.
\end{equation}

\subsection{Continuous differential forms of higher local fields}

Let $E$ be an \mbox{$n$-dimensional} local field over~$k$.

\begin{notation}\label{not:contdiffandforms}
Denote by $\widetilde{T}_{E}={\rm Der}^c_{k'}(E)$ the $E$-vector space of all {\it continuous} $k'$-linear derivations of $E$, where $k'$ is the algebraic closure of $k$ in $E$. Put $\widetilde{\Omega}^1_{E}=\Hom_E(\widetilde{T}_{E},E)$.
\end{notation}

\begin{remark}
If the extension of fields $k\subset k'$ is separable (e.g., $k$ is of characteristic zero), then any $k$-linear derivation on $E$ is also $k'$-linear.
\end{remark}

One has a natural derivation $d\colon E\to \widetilde{\Omega}^1_{E}$ given by the formula $f\longmapsto \big(\partial\mapsto \partial(f)\big)$, where $\partial\in\widetilde{T}_E$. This defines an $E$-linear map ${\Omega^1_{E}}\to \widetilde{\Omega}^1_{E}$, where~$\Omega^1_{E}$ is the module of K\"ahler differentials of $E$ over $k$. The $E$-vector spaces $\widetilde{\Omega}^i_{E}=\Lambda^i_{E} \widetilde{\Omega}^1_{E}$, $0\leqslant i\leqslant n$, form naturally a complex with respect to the de Rham differential. We call elements in $\widetilde{\Omega}^i_{E}$ {\it continuous differential forms} of $E$.

Alternatively, one can define $\widetilde{\Omega}^1_{E}$ as the initial object in the category of all $E$-vector spaces with an appropriate topology and with a continuous $k'$-linear derivation from $E$ to them~\cite[Prop.\,1.5.4]{Yek}.

\medskip

For a more explicit description of $\widetilde{\Omega}^1_{E}$, choose an isomorphism $E\simeq \LL^n(k')$ of \mbox{$n$-dimensional} local fields over $k$. Any continuous $k'$-linear derivation on $\LL^n(k')$ is uniquely determined by its values on~$t_1,\ldots,t_n$, whence we have isomorphisms
$$
\widetilde{T}_{\LL^n(k')}\simeq \bigoplus\limits_{i=1}^n \LL^n(k')\cdot\partial_{t_i}\,,\quad
\widetilde{\Omega}^1_{\LL^n(k')}\simeq \bigoplus\limits_{i=1}^n \LL^n(k')\cdot dt_i\,.
$$
We see that the $E$-linear map
$$
{{\Omega}^1_{\LL^n(k')}\simeq \Omega^1_{E}}\longrightarrow{\widetilde{\Omega}^1_{E}\simeq {\widetilde{\Omega}}^1_{\LL^n(k')}}
$$
is identified with the quotient of ${{\Omega}^1_{\LL^n(k')}}$ by the \mbox{$\LL^n(k')$-subspace} generated by all elements of type ${df-\sum\limits_{i=1}^n\frac{\partial f}{\partial t_i}dt_i}$, where $f\in\LL^n(k')$ and $\frac{\partial f}{\partial t_i}$ are defined naturally.

In general, the elements~$df$ and $\sum\limits_{l\in\ZZ^n}a_ld(t^l)$ are not equal in $\Omega^1_{\LL^n(k')}$, because the support of~$f$ may be infinite. However, $df$ and $\sum\limits_{l\in\ZZ^n}a_ld(t^l)$ become equal in $\widetilde{\Omega}^1_{\LL^n(k')}$.
Indeed, $\widetilde{\Omega}^1_{E}$ is isomorphic to the quotient of ${{\Omega}^1_{\LL^n(k')}}$ by the \mbox{$\LL^n(k')$-subspace} generated by all elements of type ${df-\sum\limits_{l\in \ZZ^n}a_ld(t^l)}$, where ${f=\sum\limits_{l\in \ZZ^n}a_lt^l\in \LL^n(k')}$; note that the infinite sum ${\sum\limits_{l\in \ZZ^n}a_ld(t^l)}$ is well-defined as an element in $\bigoplus\limits_{i=1}^n\LL^n(k')dt_i\subset \Omega^1_{\LL^n(k')}$.

\subsection{The residue map}

\begin{definition}\label{def:resLn}
The {\it residue map} for $\LL^n(k)$ over $k$ is defined as the $k$-linear map
$$
\mbox{$\res_{n}\;:\; \widetilde{\Omega}^n_{\LL^n(k)}\longrightarrow k\,,\quad \sum\limits_{l\in\ZZ^n}a_lt^ldt_1\wedge\ldots\wedge dt_n\longmapsto a_{-1\ldots-1}$}\,.
$$
\end{definition}

An important property of this residue map is that it is invariant under continuous automorphisms of the field $\LL^n(k)$ over $k$~\cite[\S\,1, Prop.\,1]{Par2},~\cite[Lem.\,6(VIII)]{Lom},~\cite[Theor.\,2.4.3]{Yek} (see also~\cite[Cor.\,5.4]{GO} for a more general context). Note that in general, the composition ${\Omega^n_{\LL^n(k)}\to \widetilde{\Omega}^n_{\LL^n(k)}\stackrel{\res_n}\to k}$ is not invariant under all automorphisms of the field~$\LL^n(k)$ over~$k$, including non-continuous ones~\cite[Ex.\,2.4.24]{Yek}.

\begin{example}
For simplicity, let $n=2$. One could define naively a two-dimensional residue of a $2$-form of $t_1,t_2$ as the composition of the residue with respect to $t_2$ with values in $1$-forms of $t_1$ followed by the residue with respect to $t_1$. While the composition is invariant, being equal to $\res_2$, each of the intermediate steps does depend on a choice of coordinates.

Indeed, consider the differential form
$$
\omega=(t_1t_2^{-2}+t_1^{-1}t_2^{-1})dt_1\wedge dt_2\in \widetilde{\Omega}^2_{\LL^2(k)}
$$
and the continuous automorphism of $\LL^2(k)=k((t_1))((t_2))$ over $k$ that sends $t_1$ to $t_1+t_2$ and preserves $t_2$. Let ${\omega'=\big((t_1+t_2)t_2^{-2}+(t_1+t_2)^{-1}t_2^{-1}\big)dt_1\wedge dt_2}$ be the image of $\omega$ under this automorphism. Then we have the decompositions of the forms $\omega$ and $\omega'$ with respect to the variable $t_2$
$$
\omega=(t_1dt_1)\wedge t_2^{-2}dt_2+(t_1^{-1}dt_1)\wedge t_2^{-1}dt_2\,,
$$
$$
\mbox{$\omega'=(t_1dt_1)\wedge t_2^{-2}dt_2+\big((t_1^{-1}+1)dt_1\big)\wedge t_2^{-1}dt_2+\sum\limits_{l\geqslant 0}\big((-1)^{l+1}t_1^{-l-2}dt_1\big)\wedge t_2^ldt_2$}\,.
$$
Thus the coefficients at $t_2^{-1}dt_2$ in the forms $\omega$ and $\omega'$ are equal to $t_1^{-1}dt_1$ and $(t_1^{-1}+1)dt_1$, respectively. Though these differential forms in $\widetilde{\Omega}^1_{k((t_1))}$ are different, they have equal residues, i.e., coefficients at $t_1^{-1}dt_1$. We have $\res_2(\omega)=\res_2(\omega')=1$.
\end{example}

Invariance of the residue map from Definition~\ref{def:resLn} ensures that the following construction is well-defined.

\begin{definition}\label{defin:residueinv}
Given an $n$-dimensional local field $E$ over $k$, the {\it residue map} for $E$ over~$k$
$$
\res_{E}\;:\; \widetilde{\Omega}^n_E\longrightarrow k
$$
is equal to the composition
$$
\widetilde{\Omega}^n_E\stackrel{\sim}\longrightarrow \widetilde{\Omega}^n_{\LL^n(k')}\stackrel{\res_n}\longrightarrow k'\stackrel{\tr_{k'/k}}\longrightarrow k\,,
$$
where the first map is any isomorphism induced by a continuous isomorphism $E\simeq \LL^n(k')$ of $n$-dimensional local fields over $k$.
\end{definition}

Clearly, $\res_{E}$ is invariant under continuous automorphisms of the field $E$ over $k$.

\medskip

\begin{notation}
Given $f\in \LL^n(k)$, denote by $\CT(f)\in k$ the constant term $a_{0\ldots 0}$ of $f=\sum\limits_{l\in\Z^n}a_lt^l$.
\end{notation}

The $k'$-linear pairing
$$
\LL^n(k')\times \LL^n(k')\longrightarrow k'\,,\quad  (f,g)\longmapsto \CT(fg)\,,
$$
defines an isomorphism of $k'$-vector spaces between $\LL^n(k')$ and the space $\Hom_{k'}^c\big(\LL^n(k'),k'\big)$ of all continuous $k'$-linear functionals on $\LL^n(k')$, see~\cite[Prop.\,6.1]{GO}.

It follows that for any~$i$, $0\leqslant i\leqslant n$, the $k'$-linear pairing
$$
\widetilde{\Omega}^i_{\LL^n(k')}\times \widetilde{\Omega}^{n-i}_{\LL^n(k')}\longrightarrow k'\,,\quad (\omega,\eta)\longmapsto \res_n(\omega\wedge\eta)\,,
$$
defines an isomorphism of $k'$-vector spaces ${\widetilde{\Omega}^i_{\LL^n(k')}\simeq\Hom_{k'}^c\big(\widetilde{\Omega}^{n-i}_{\LL^n(k')},k'\big)}$. Here, as usual, $\Hom_{k'}^c(-,k')$ denotes the space of continuous $k'$-linear maps and we consider the natural topology of the finite-dimensional vector space $\widetilde{\Omega}^i_{\LL^n(k')}$ over $\LL^n(k')$ identifying it with $\LL^n(k')^{\oplus d}$ for some $d$ by choosing a basis (this is well-defined, because multiplication by an element is continuous in~$\LL^n(k')$).

\begin{remark}\label{remark:perfectpairing}
Recall that the $k$-bilinear form $k'\times k'\to k$, $(a,b)\mapsto \tr_{k'/k}(ab)$, is non-degenerate if and only if the extension $k\subset k'$ is separable. This implies that for any $n$-dimensional local field~$E$ over $k$ with a separable extension of fields $k\subset k'$ and for any $i$, $0\leqslant i\leqslant n$, the $k$-linear {\it residue pairing}
\begin{equation}\label{eq:respair}
\langle\cdot,\cdot\rangle_E\;:\;\widetilde{\Omega}^i_{E}\times \widetilde{\Omega}^{n-i}_{E}\longrightarrow k\,,\quad
\langle\omega,\eta\rangle_E=\res_E(\omega\wedge\eta)\,,
\end{equation}
defines an isomorphism of $k$-vector spaces
$$
\widetilde{\Omega}^i_{E}\stackrel{\sim}\longrightarrow \Hom_k^c\big(\widetilde{\Omega}^{n-i}_{E},k\big)\,,\quad \omega\longmapsto\big(\eta\mapsto \langle\omega,\eta\rangle_E\big)\,.
$$
\end{remark}

\section{Completion along branches of flags}\label{sec:compeltion}

\subsection{Flags on varieties}\label{subsec:flags}

Let $X$ be a possibly singular equidimensional variety over $k$ of dimension $n$.

\begin{definition}
A {\it complete flag} on $X$ is a maximal collection $(X^0\subset X^1\subset\ldots \subset X^n\subset X)$ of embedded closed irreducible subvarieties $X^i$ in $X$ such that $X^i\ne X^j$ for $i\ne j$.
\end{definition}

Clearly, for each $i$, $0\leqslant i\leqslant n$, we have $\dim(X^i)=i$. In particular, $X^0$ is a closed point on~$X$ and $X^n$ is an irreducible component of~$X$.

The next notion is taken from~\cite{Par3}.

\begin{definition}\label{def:branchflag}
A {\it branch} of a complete flag $(X^0\subset \ldots \subset X^n\subset X)$ on $X$ is a collection of morphisms of varieties
$$
\Phi=(\widetilde{X}^0\stackrel{\phi_0}\longrightarrow \widetilde{X}^1\stackrel{\phi_1}\longrightarrow\ldots \stackrel{\phi_{n-1}}\longrightarrow \widetilde{X}^n\stackrel{\phi_n}\longrightarrow X)\,,
$$
where for each $i$, $0\leqslant i\leqslant n$, the variety $\widetilde{X}^i$ is normal and irreducible, $\dim(\widetilde{X}^i)=i$, the morphism $\phi_i$ is finite and birational onto $\phi_i(\widetilde{X}_i)$, i.e., $\phi_i$ is the normalization of $\phi_i(\widetilde{X}_i)$, and the image of the composition ${\phi_n\circ\ldots\circ\phi_i\colon \widetilde{X}^i\to X}$ coincides with $X^i$.
\end{definition}

\begin{example}\label{examp:branchflag}
Let $X$ be a normal irreducible surface, $C$ be an irreducible curve on $X$, and ${P\in C}$ be a closed point. Then the branches of the complete flag $(P\subset C\subset X=X)$ are of the form $(\widetilde{P}\to \widetilde{C}\to X\stackrel{\rm id}\to X)$, where $\widetilde{C}\to C$ is the normalization of $C$ and $\widetilde{P}$ is a point in the preimage of $P$ in $\widetilde{C}$.
\end{example}

Given a branch of a complete flag, we have the following commutative diagram:
$$
\begin{CD}
\widetilde{X}^0 @>\phi_0>> \widetilde{X}^1 @>\phi_1>>\ldots @>\phi_{n-1}>>\widetilde{X}^n @>\phi_n>> X \\
@V\pi_0 VV @V\pi_1 VV @. @V\pi_n VV @| \\
X^0 @>>> X^1 @>>>\ldots @>>>X^n @>>> X\,,
\end{CD}
$$
where for each $i$, $0\leqslant i\leqslant n$, the morphism $\pi_i$ is induced by the composition ${\phi_n\circ\ldots\circ \phi_i\colon \widetilde{X}^i\to X}$ whose image is $X^i$. By Definition~\ref{def:branchflag}, the morphisms $\pi_i$ are surjective and finite.

Here is an explicit construction of an arbitrary branch. First, take the normalization ${\widetilde{X}^n\to X^{n}}$ and define $\phi_n$ as the composition ${\widetilde{X}^n\to X^{n}\hookrightarrow X}$. Now, suppose we have constructed ${\widetilde{X}^i\stackrel{\phi_i}\longrightarrow \ldots \stackrel{\phi_{n-1}}\longrightarrow \widetilde{X}^n\stackrel{\phi_n}\longrightarrow X}$ such that the conditions from Definition~\ref{def:branchflag} are satisfied for ${\phi_i,\ldots,\phi_n}$. In particular, by the inductive hypothesis, the morphism ${\pi_i\colon \widetilde{X}^i\to X^i}$ is finite surjective. Choose an irreducible component $D^{i-1}$ of $\pi_i^{-1}(X^{i-1})$ of dimension~${i-1}$ (in general, there might be components of smaller dimensions when $X^{i}$ is not normal\footnote{For example, let $\rho\colon \Ab^1\to C$ be the normalization of a nodal curve that identifies points $p\ne q$ on $\Ab^1$, consider the normalization $\pi=(\rho,{\rm id})$ from $\widetilde{X}=\Ab^1\times\Ab^1$ to $X=C\times \Ab^1$, let $\Delta\subset \widetilde{X}$ be the diagonal, and put $D=\pi(\Delta)$. Then $D\subset X$ is an irreducible curve and $\pi^{-1}(D)=\Delta\sqcup\{(p,q),(q,p)\}$.}). Then, take the normalization ${\widetilde{X}^{i-1}\to D^{i-1}}$ and define $\phi_{i-1}$ as the composition ${\widetilde{X}^{i-1}\to D^{i-1}\hookrightarrow \widetilde{X}^i}$.

In particular, there are finitely many branches for a given complete flag on $X$.

For example, if all terms $X^i$ of a complete flag on $X$ are normal, or, more generally, if all~$X^i$ are normal at the generic point of~$X^{i-1}$, then there is only one branch of the flag.

\medskip

Let $\Phi=(\widetilde{X}^0\stackrel{\phi_0}\longrightarrow \widetilde{X}^1\stackrel{\phi_1}\longrightarrow\ldots \stackrel{\phi_{n-1}}\longrightarrow \widetilde{X}^n\stackrel{\phi_n}\longrightarrow X)$ be a branch of a complete flag on $X$ as above and let $\Psi=(\widetilde{Y}^0\stackrel{\psi_0}\longrightarrow \widetilde{Y}^1\stackrel{\psi_1}\longrightarrow\ldots \stackrel{\psi_{m-1}}\longrightarrow \widetilde{Y}^m\stackrel{\psi_m}\longrightarrow Y)$ be a branch of a complete flag on an equidimensional variety $Y$ of dimension~$m$.

\begin{definition}\label{def:morphismofbranches}
Given a morphism of equidimensional varieties $f\colon X\to Y$, a {\it morphism of branches of complete flags} from $\Phi$ to $\Psi$ consists of a surjective non-decreasing map
$$
\lambda\;:\;\{0,\ldots,n\}\longrightarrow \{0,\ldots,m\}
$$
and a collection of dominant morphisms $f_i\colon \widetilde{X}^i\to \widetilde{Y}^{\lambda(i)}$, where $0\leqslant i\leqslant n$, such that the following diagram is commutative:
$$
\begin{CD}
\widetilde{X}^0 @>\phi_0>> \widetilde{X}^{1} @>\phi_1>>\ldots @>\phi_{i-1}>> \widetilde{X}^{i} @>\phi_{i}>>\ldots @>\phi_{n-1}>>\widetilde{X}^n @>\phi_n>> X\\
@V f_0 VV @V f_1 VV @. @V f_i VV @. @V f_n VV @V f VV \\
\widetilde{Y}^0 @>>> \widetilde{Y}^{\lambda(1)} @>>>\ldots @>>> \widetilde{Y}^{\lambda(i)} @>>>\ldots @>>>\widetilde{Y}^m @>\psi_m>> Y\,,
\end{CD}
$$
where for each $i$, $0\leqslant i\leqslant n-1$, the morphism $\widetilde{Y}^{\lambda(i)}\to \widetilde{Y}^{\lambda(i+1)}$ is the identity if $\lambda(i)=\lambda(i+1)$ and is equal to $\psi_{\lambda(i)}$ otherwise.
\end{definition}

In particular, we have $n\geqslant m$ and $f$ maps the selected irreducible component $X^n$ of $X$ dominantly onto the selected irreducible component $Y^m$ of $Y$.

\medskip

The advantage of considering branches of complete flags is that, unlike arbitrary complete flags, they give a sequence of irreducible divisors $\phi_{i-1}(\widetilde{X}^{i-1})$ on normal irreducible varieties~$\widetilde{X}^i$, which, in turn, determines a well-defined sequence of discrete valuations on the fields of rational functions on $\widetilde{X}^i$.

\subsection{Iteratively valued fields}\label{compl:iterfields}

By a discrete valuation on a field we mean a rank-one discrete valuation and we assume it to be surjective as a map to $\Z\cup\{\infty\}$. A discrete valuation on a field is trivial on a subfield if the discrete valuation equals~$0$ on all non-zero elements of the subfield.

\medskip

Let $n\geqslant 0$ be a non-negative integer.

\begin{definition}\label{def:multivalfield}
An {\it $n$-iteratively valued field} is a field $K$ with a sequence of discrete valuations~$\nu_i$ on the fields~$K^i$, where $1\leqslant i\leqslant n$, $K^n=K$, and for each $i$, the field~$K^{i-1}$ is the residue field associated with the discrete valuation~$\nu_i$ on~$K^i$. We denote by $\Oc_K$ the valuation ring associated with $\nu_n$ when $n\geqslant 1$. For $n=0$, a $0$-iteratively valued field is just a field without an additional structure.

\end{definition}

Note that the last residue field $K^0$ is not endowed with a discrete valuation.

An {\it iteratively valued field over a field $k$} is an iteratively valued field $K$ together with an embedding of fields $k\subset K$ such that all discrete valuations $\nu_i$, $1\leqslant i\leqslant n$, are trivial on $k$.

\begin{example}\label{examp:multivalued}
\hspace{0cm}
\begin{itemize}
\item[(i)]
A branch of a complete flag on an equidimensional variety $X$ over $k$ defines an $n$-iteratively valued field over $k$. Namely, with the notation of Definition~\ref{def:branchflag}, for each $i$, $1\leqslant i\leqslant n$, we have $K^i=k(\widetilde{X}^i)$ and~$\nu_i$ is defined by the irreducible divisor~$\phi_{i-1}(\widetilde{X}^{i-1})$ on the normal irreducible variety~$\widetilde{X}^i$.
\item[(ii)]
As a particular case of~(i), we obtain an $n$-iteratively valued field structure on the field $k(t_1,\ldots,t_n)$ over $k$, where for each $i$, $1\leqslant i\leqslant n$, we have $K^i=k(t_1,\ldots,t_i)$ and~$\nu_i=\nu_{t_i}$ is the $t_i$\,-adic valuation.
\item[(iii)]
As in~(ii), the field $\LL^n(k)=k((t_1))\ldots((t_n))$ has a natural structure of an $n$-iteratively valued field over~$k$. Namely, for each $i$, $1\leqslant i\leqslant n$, we have
$$
K^i=\LL^i(k)=k((t_1))\ldots((t_i))
$$
and~$\nu_i=\nu_{t_i}$.
\end{itemize}
\end{example}

We will usually consider the structure of iteratively valued fields on the fields $k(t_1,\ldots,t_n)$ and $\LL^n(k)$ as in Example~\ref{examp:multivalued}(ii) and (iii), respectively.

\medskip

Let $K$ be an $n$-iteratively valued field with discrete valuations $\nu_1,\ldots,\nu_n$ and let $L$ be an $m$-iteratively valued field with discrete valuations $\mu_1,\ldots,\mu_m$.

\begin{definition}\label{defin:morphismiter}
A {\it morphism} (or {\it extension}) {\it of iteratively valued fields} from $K$ to $L$ is an extension of fields $K\subset L$ such that $n\leqslant m$ and one of the following conditions holds:
\begin{itemize}
\item[(i)] the discrete valuation $\mu_m$ is trivial on $K$ and the induced extension of fields ${K=K^n\subset L^{m-1}}$ is a morphism from an $n$-iteratively valued field to an \mbox{$(m-1)$-iteratively} valued field (whence $n\leqslant m-1$);
\item[(ii)] the discrete valuation $\mu_m$ satisfies $\mu_m|_K=e\cdot\nu_n$, where $e$ is a positive natural number, and the induced extension of fields $K^{n-1}\subset L^{m-1}$ is a morphism from an \mbox{$(n-1)$-iteratively} valued field to an $(m-1)$-iteratively valued field (whence $n\geqslant 1$).
\end{itemize}
When $n=m=0$, we consider just extensions of fields. Denote by $\Hom^v(K,L)$ the set of morphisms of iteratively valued fields.
\end{definition}

In particular, for $n=0$, the condition above is equivalent to the triviality of all discrete valuations $\mu_i$, $1\leqslant i\leqslant m$, on~$K$.

Clearly, a morphism of iteratively valued fields $K\subset L$ induces an extension of the last residue fields $K^0\subset L^0$.

We similarly define morphisms of iteratively valued fields over a field $k$ and denote the set of such morphisms by $\Hom^v_k(K,L)$.

One checks easily that morphisms of iteratively valued fields are closed under composition, whence iteratively valued fields (over $k$) form a category.

\begin{remark}\label{remark:itervalisom}
Let $\varphi\colon K\to K$ be an automorphism of an iteratively valued field. Then~$\varphi$ is an automorphism of $K$ as a field, $\nu_n$ is invariant under $\varphi$, $\nu_{n-1}$ is invariant under the induced automorphism of $K^{n-1}$ and so on. This follows from the fact that  discrete valuations that we consider are surjective as maps to $\Z\cup\{\infty\}$.
\end{remark}

%\begin{remark}
%Let $\varphi\colon K\to K$ be a morphism of iteratively valued fields such that $\varphi$ is an isomorphism of fields. Then $\varphi$ is also an %isomorphism of iteratively valued fields. Indeed, this is equivalent to the following: given two collections of discrete valuations %$\nu_1,\ldots,\nu_n$ and $\mu_1\ldots,\mu_m$ on a field $K$, the identical map on $K$ is a morphism of iteratively valued fields if and only if %$n=m$ and $\nu_i=\mu_i$ for all $1\leqslant i\leqslant n$. The show that latter one should use that discrete valuations that we consider are %surjective as maps to $\Z\cup\{\infty\}$.
%\end{remark}

\begin{example}
Given a morphism of branches of complete flags on equidimensional irreducible varieties over $k$, we obtain a morphism of the corresponding iteratively valued fields over $k$ defined as in Example~\ref{examp:multivalued}(i).
\end{example}

\subsection{Special collections of elements in iteratively valued fields}

Let $L$ be an \mbox{$m$-iteratively} valued field over $k$ with discrete valuations $\mu_1,\ldots,\mu_m$.

\begin{notation}\label{nota:HH}
For $1\leqslant n\leqslant m$, let $\HH_n(L)$ be the set of all collections $(\varphi_1,\ldots,\varphi_n)$ of non-zero elements in~$L$ such that $\mu_{m}(\varphi_1)=0,\ldots,\mu_{m}(\varphi_{n-1})=0$ and one of the following conditions holds:
\begin{itemize}
\item[(i)] $\mu_{m}(\varphi_n)=0$ and the collection $(\bar\varphi_1,\ldots,\bar\varphi_{n})$ of classes of $\varphi_i$ in the quotient $L^{m-1}$ of~$\Oc_{L}$ belongs to $\HH_{n}(L^{m-1})$ (whence $n\leqslant m-1$);
\item[(ii)] $\mu_{m}(\varphi_n)>0$ and $(\bar\varphi_1,\ldots,\bar\varphi_{n-1})\in\HH_{n-1}(L^{m-1})$ (whence $n\geqslant 1$).
\end{itemize}
For $n=0$, the set $\HH_{0}(L)$ is a one-element set.
\end{notation}

We will use the following simple standard fact, which we prove for the sake of completeness.

%\begin{lemma}\label{lemma:valtriv}
%Let $F\subset E$ be an extension of fields and let $\nu$ be a discrete valuation on $E$. Then $\nu$ is trivial on $F$ if and only if $F$ is %contained in the valuation ring $\Oc_E$ defined by~$\nu$.
%\end{lemma}
%\begin{proof}
%One implication is obvious. For the other implication note that if $F\subset \Oc_E$, then $F$ does not intersect with the maximal ideal of %$\Oc_E$.
%\end{proof}

\begin{lemma}\label{lemma:valstandard}
%\hspace{0cm}
%\begin{itemize}
%\item[(i)]
Let $F\subset E$ be an extension of fields, let $\nu$ be a discrete valuation on $E$ such that $\nu$ is trivial on $F$, and let $0\ne t\in E$ be such that $\nu(t)>0$. Then $t$ is transcendental over~$F$ and the restriction of $\nu$ to $F(t)$ is equal to $\nu(t)\cdot \nu_t$.
%\item[(ii)]
%Let $F((t))\subset E$ be an extension of fields and let $\nu$ be a discrete valuation on $E$ such that $\nu$ is trivial on $F$ and $F[[t]]\subset %\Oc_E$. If $\nu(t)=0$, then $\nu$ is trivial on $F((t))$. If~$\nu(t)>0$, then $\nu|_{F((t))}=e\cdot \nu_t$, where $e$ is a positive natural %number.
%\end{itemize}
\end{lemma}
\begin{proof}
Suppose that $t$ is algebraic over $F$ and $P\in F[X]$ is the minimal polynomial. Since $\nu(t)>0$ and $\nu$ is trivial on $F$, we see that $\nu\big(P(t)\big)=0$, which contradicts the condition~{$P(t)=0$}.

For any element $f=a_rt^r+\ldots+a_st^s\in F[t]$, where $0\ne a_r\in F$, we have $\nu(a_it^i)=i\nu(t)$. Therefore, $\nu(f)=\nu(t)r$ and ${\nu|_{F(t)}=\nu(t)\cdot\nu_t}$.
\end{proof}

\begin{lemma}\label{lemma:algindep}
The following statements hold.
\begin{itemize}
\item[(i)]
For any morphism $\varphi\colon k(t_1,\ldots,t_n)\to L$ of iteratively valued fields over $k$, we have $\big(\varphi(t_1),\ldots,\varphi(t_n)\big)\in\HH_n(L)$, where we consider the structure of an $n$-iteratively valued field on $k(t_1,\ldots,t_n)$ as in Example~\ref{examp:multivalued}(ii).
\item[(ii)]
For any collection $(\varphi_1,\ldots,\varphi_n)\in\HH_n(L)$, the elements $\varphi_1,\ldots,\varphi_n$ are algebraically independent over $k$ and the morphism of fields $\varphi\colon k(t_1,\ldots,t_n)\to L$ over $k$ given by $\varphi(t_i)=\varphi_i$, where $1\leqslant i\leqslant n$, is a morphism of iteratively valued fields.
\end{itemize}
\end{lemma}
\begin{proof}
(i) This is proved directly by induction on $m$.

(ii) The proof is also by induction on $m$. The case $m=0$ is void. Let us make an induction step from $m-1$ to $m$.

Put $r=n$ if $\mu_m(\varphi_n)=0$ and put $r=n-1$ if $\mu_m(\varphi_n)>0$. By the inductive hypothesis, the classes $\bar \varphi_1,\ldots,\bar \varphi_{r}$ in $L^{m-1}$ are algebraically independent over $k$. Thus, the elements $\varphi_1,\ldots,\varphi_{r}\in \Oc_L$ are algebraically independent over $k$ and the subring $k[\varphi_1,\ldots,\varphi_{r}]\subset\Oc_L$ is sent isomorphically to its image in $L^{m-1}$. We see that the intersection of $k[\varphi_1,\ldots,\varphi_{r}]$ with the maximal ideal of $\Oc_L$ is trivial. Therefore, $\mu_m$ is trivial on $k[\varphi_1,\ldots,\varphi_{r}]$ and hence $\mu_m$ is trivial on the subfield $k(\varphi_1,\ldots,\varphi_{r})\subset L$.

When $\mu_m(\varphi_n)=0$, i.e. $r=n$, we are done by the inductive hypothesis.

When $\mu_m(\varphi_n)>0$, i.e. $r=n-1$, by Lemma~\ref{lemma:valstandard}, the element $\varphi_n$ is transcendental over $k(\varphi_1,\ldots,\varphi_{n-1})$ and the restriction of $\mu_m$ to $k(\varphi_1,\ldots,\varphi_{n-1},\varphi_n)$ is equal to ${\mu_m(\varphi_n)\cdot\nu_{\varphi_n}}$. Using inductive hypothesis again, we see that $k(\varphi_1,\ldots,\varphi_n)\subset L$ is an extension of iteratively valued fields, which proves the needed statement.
\end{proof}

\begin{corollary}\label{cor:HomHH}
There is a bijection
$$
\Hom_k^v\big(k(t_1,\ldots,t_n),L)\stackrel{\sim}\longrightarrow \HH_n(L)\,,\quad \varphi\longmapsto \big(\varphi(t_1),\ldots,\varphi(t_n)\big)\,.
$$
\end{corollary}
%\begin{proof}
%Lemma~\ref{lemma:algindep} gives maps between the sets in question in both directions. By construction, one composition equals identity. Another %composition is equal to identity, because any morphism of fields $k(t_1,\ldots,t_n)\hookrightarrow L$ is defined uniquely by its values on $t_i$, %$1\leqslant i\leqslant n$.
%\end{proof}

Here is a particular type of collections in $\HH_n(K)$ for an $n$-iteratively valued field~$K$ with discrete valuations $\nu_1,\ldots,\nu_n$.

\begin{definition}\label{def:system_of_local}
For $n\geqslant 1$, a collection $(t_1,\ldots,t_n)$ of elements in~$K$ is called a {\it system of local parameters} if $\nu_n(t_1)=0,\ldots,\nu_n(t_{n-1})=0$, $\nu_n(t_n)=1$, and the collection $(\bar t_1,\ldots,\bar t_{n-1})$ of classes of~$t_i$ in the quotient $K^{n-1}$ of $\Oc_K$ is a system of local parameters in $K^{n-1}$. For $n=0$, a system of local parameters is an empty collection.
\end{definition}

\subsection{Iteratively valued fields and higher local fields}

Consider the structure of iteratively valued fields on the higher local fields $\LL^n(k)=k((t_1))\ldots((t_n))$ as in Example~\ref{examp:multivalued}(iii).

\begin{remark}\label{lem:itvalcont}
Given finite extensions of fields $k\subset k'$ and $k\subset k''$, isomorphism~\eqref{eq:isomhighrlocalextscal} and the fact that $k'$ and $k''$ are algebraic closures of $k$ in $\LL^n(k')$ and $\LL^m(k'')$, respectively, provide natural bijections
$$
\Hom^c_k\big(\LL^n(k'),\LL^m(k'')\big)\stackrel{\sim}\longrightarrow\Hom_k(k',k'')\times \Hom^c_{k''}\big(\LL^n(k''),\LL^m(k'')\big)\,,
$$
$$
\Hom^v_k\big(\LL^n(k'),\LL^m(k'')\big)\stackrel{\sim}\longrightarrow\Hom_k(k',k'')\times \Hom^v_{k''}\big(\LL^n(k''),\LL^m(k'')\big)\,.
$$
\end{remark}

We will also use the following elementary fact.

\begin{lemma}\label{lemma:valstandardseries}
Let $F((t))\subset E$ be an extension of fields, where $t$ is a formal variable. Let $\nu$ be a discrete valuation on~$E$ such that $\nu$ is trivial on $F$ and the valuation ring of $\nu$ contains~$F[[t]]$. If $\nu(t)=0$, then~$\nu$ is trivial on $F((t))$. If~$\nu(t)>0$, then $\nu|_{F((t))}=\nu(t)\cdot \nu_t$.
\end{lemma}
\begin{proof}
Suppose that $\nu(t)=0$. Then the valuation ring $\Oc_E$ of $\nu$ contains~$F((t))=F[[t]][t^{-1}]$. The intersection of the field $F((t))$ with the maximal ideal of $\Oc_E$ is trivial, whence $\nu$ is trivial on~$F((t))$.

Suppose that $\nu(t)>0$. For any series $f\in F[[t]]$ with $\nu_t(f)=r$, we have $f=a_rt^r+t^{r+1}g$, where $0\ne a_r\in F$, $g\in F[[t]]$. Since $\nu(a_rt^r)=\nu(t)r$ and $\nu(t^{r+1}g)\geqslant \nu(t)(r+1)$, we see that $\nu(f)=\nu(t)r$. Thus, ${\nu|_{F((t))}=\nu(t)\cdot\nu_t}$.
\end{proof}

One shows easily that the set~$\HH_{n}\big(\LL^m(k)\big)$ coincides with the set $\HH_{m,n}(k)$ from~\cite[Def.\,4.5]{GO}, where the latter is defined in terms of a higher-dimensional valuation on $\LL^m(k)$. Thus, it follows from~\cite[Theor.\,4.7]{GO} that there is a bijection (see Definition~\ref{def:higherloc}):
\begin{equation}\label{eq:GorOsi}
\Hom^c_k\big(\LL^n(k),\LL^m(k)\big)\stackrel{\sim}\longrightarrow\HH_{n}\big(\LL^m(k)\big)\,,\quad \psi\longmapsto\big(\psi(t_1),\ldots,\psi(t_n)\big)\,.
\end{equation}

\begin{proposition}\label{prop:cont}
For finite extensions of fields $k\subset k'$ and $k\subset k''$, the following holds:
\begin{itemize}
\item[(i)]
there is a bijection
$$
\Hom^c_k\big(\LL^n(k'),\LL^m(k'')\big)\stackrel{\sim}\longrightarrow\Hom_k(k',k'')\times\HH_{n}\big(\LL^m(k'')\big)\,,
$$
$$
\psi\longmapsto\big(\psi|_{k'},(\psi(t_1),\ldots,\psi(t_n))\big)\,;
$$
\item[(ii)]
any continuous morphism from $\LL^n(k')$ to $\LL^m(k'')$ is a morphism of iteratively valued fields.
\end{itemize}
\end{proposition}
\begin{proof}
(i) This follows from Remark~\ref{lem:itvalcont} and bijection~\eqref{eq:GorOsi}

(ii) Using Remark~\ref{lem:itvalcont} again, we reduce the needed statement to the case $k'=k''=k$. Further, the proof is by induction on $m$. The case $m=0$ is void. Let us make an induction step from $m-1$ to $m$.

By bijection~\eqref{eq:GorOsi}, for any continuous morphism of $k$-algebras $\psi\colon\LL^n(k)\to \LL^m(k)$, we have that ${\big(\psi(t_1),\ldots,\psi(t_n)\big)\in\HH_n\big(\LL^m(k)\big)}$. Hence, by Lemma~\ref{lemma:algindep}(ii), the composition ${k(t_1,\ldots,t_n)\to \LL^n(k)\stackrel{\psi}\to \LL^m(k)}$ is a morphism of iteratively valued fields.

For convenience, denote by $s_1,\ldots,s_m$ the standard system of local parameters in $\LL^m(k)$, i.e., $\LL^m(k)=k((s_1))\ldots((s_m))$. Since the restriction of $\nu_{s_m}$ to~$\psi\big(k(t_1,\ldots,t_{n-1})\big)$ is trivial and $\nu_{s_m}\big(\psi(t_n)\big)\geqslant 0$, we see that ${k(t_1,\ldots,t_{n-1})[t_n]}$ is sent by $\psi$ to the valuation ring of~$\nu_{s_m}$, i.e. to~${\LL^{m-1}(k)[[s_m]]}$. Since  $k(t_1,\ldots,t_{n-1})[t_n]\subset \LL^{n-1}(k)[[t_n]]$ is dense, the subset $\LL^{m-1}(k)[[s_m]]\subset \LL^m(k)$ is closed, and $\psi$ is continuous, we obtain that $\LL^{n-1}(k)[[t_n]]$ is sent by~$\psi$ to $\LL^{m-1}(k)[[s_m]]$. We see that the valuation ring of the restriction of $\nu_{s_m}$ to $\LL^n(k)$ contains $\LL^{n-1}(k)[[t_n]]$. Finally, combine Lemma~\ref{lemma:valstandardseries} and the inductive hypothesis.
\end{proof}

\begin{remark}\label{remark:itervshigherlocal}
\hspace{0cm}
\begin{itemize}
\item[(i)]
By Remark~\ref{remark:itervalisom} and Proposition~\ref{prop:cont}(ii), the structure of an iteratively valued field over $k$ on $\LL^n(k')$ is invariant under its continuous automorphisms. Thus, the structure of an $n$-iteratively valued field over $k$ is well-defined for any \mbox{$n$-dimensional} local field over $k$ and we obtain a functor from the category of higher local fields over $k$ to the category of iteratively valued fields over $k$.
\item[(ii)]
The functor in (i) is clearly faithful but it is not full. For instance, when $k$ is of characteristic zero, the automorphism of $\LL^2(k)$ constructed by Yekutieli~\cite[Ex.\,2.4.24]{Yek}, see also~\cite[Ex.\,3.5]{GOFunc}, is not continuous but it is an automorphism of a $2$-iteratively valued field.
\end{itemize}
\end{remark}

\subsection{Unramified extensions of iteratively valued fields}\label{subsec:unramified}

Let $K$ be an $n$-iteratively valued field with discrete valuations $\nu_1,\ldots,\nu_n$ and let $L$ be an $m$-iteratively valued field with discrete valuations $\mu_1,\ldots,\mu_m$.

\begin{definition}\label{defin:unram}
An extension of iteratively valued fields $K\subset L$ is {\it unramified} if it is finite and separable, we have $m=n$, the discrete valuation $\mu_n$ satisfies $\mu_n|_K=\nu_n$, and the induced extension of $(n-1)$-iteratively valued fields $K^{n-1}\subset L^{n-1}$ is unramified.
\end{definition}

In particular, for $n=0$, unramified extensions are the same as finite separable extensions.

\medskip

Example~\ref{examp:multivalued}(i) justifies the following term.

\begin{definition}
An $n$-iteratively valued field $K$ over $k$ is {\it of geometric type} if $K$ is finitely generated over $k$, the transcendence degree $\trdeg(K/k)$ of $K$ over $k$ equals $n$, and $K^0$ is separable over $k$.
\end{definition}

The following result provides a source of unramified extensions of iteratively valued fields, which is be crucial for us. We owe D.\,V.\,Osipov the main idea of this lemma.

\begin{lemma}\label{lemma-Osipov}
Suppose that $K$ is an $n$-iteratively valued field over $k$ of geometric type. Let~${(t_1,\ldots,t_n)}$ be a system of local parameters in~$K$. Then $k(t_1,\ldots,t_n)\subset K$ is an unramified extension of iteratively valued fields, where we consider the structure of an iteratively valued field on~$k(t_1,\ldots,t_n)$ from Example~\ref{examp:multivalued}(ii).
\end{lemma}
\begin{proof}
The proof is by induction on $n$. The case $n=0$ is implied by separability of the extension $k\subset K^0$. Let us make an induction step from $n-1$ to $n$.

Since $(t_1,\ldots,t_n)\in \HH_n(K)$, by Lemma~\ref{lemma:algindep}(ii), we have an embedding of iteratively valued fields $k(t_1,\ldots,t_n)\subset K$. Put $F=k(t_1,\ldots,t_{n-1})$. Since $\trdeg(K/k)=n$, the extension ${F(t_n)\subset K}$ is algebraic. Also, the restriction of $\nu_n$ to $F(t_n)$ is the $t_n$-adic valuation.

Since $K$ is finitely generated over $k$, the extension of fields ${F(t_n)\subset K}$ is associated with a finite morphism $f\colon C\to D$ of regular curves over $F$ with $F(D)\simeq F(t_n)$, $F(C)\simeq K$. Moreover, we can assume that the discrete valuation $\nu_n$ on $K$ and the $t_n$-adic valuation on~$F(t_n)$ correspond to closed points $x\in C$ and $y\in D$, respectively, such that $f(x)=y$. In particular, the extension of the residue fields $F\simeq F(y)\subset K^{n-1}\simeq F(x)$ is finite.

Therefore, the $(n-1)$-iteratively valued field $K^{n-1}$ over $k$ is of geometric type and $(t_1,\ldots,t_{n-1})$ is a system of local parameters for $K^{n-1}$. Applying the inductive hypothesis, we see that the only condition that remains to be checked is separability of the finite extension of fields~${F(t_n)\subset K}$.

Let $F(t_n)'\subset K$ be the separable closure of $F(t_n)$ in $K$. Then we have a factorization of~$f$ as the composition $C\stackrel{f'}\to D'\to D$, where $D'$ is a regular curve over $F$ and $f'$ is purely inseparable. Put $y'=f'(x)$. The extension of fields ${F(t_n)'\subset K}$ and the extension of the residue fields ${F(y')\subset F(x)}$ are both purely inseparable. The schematic preimage of~$y'$ in~$C$ is $x$, because the morphism $f'$ is purely inseparable and the pull-back of a local parameter at~$y'$ is a local parameter at $x$ as the same holds for the pair of points~$x$ and~$y$. Therefore, the extensions of fields ${F(t_n)'\subset K}$ and ${F(y')\subset F(x)}$ have the same degree. On the other hand, the extension of fields ${F\simeq F(y)\subset K^{n-1}\simeq F(x)}$ is separable by the inductive hypothesis. Therefore, $F(y')=F(x)$ and $F(t_n)'=K$, which shows separability of the extension of fields~${F(t_n)\subset K}$.
\end{proof}

The following lemma is a generalization of the corresponding well-known statement for fields with one discrete valuation. The proof of the lemma is based on a reduction to the case of fields with one discrete valuation.

\begin{lemma}\label{lemma:unramified}
Let $K\subset L$ be an unramified extension of $n$-iteratively valued fields and let $K\subset E$ be an extension of iteratively valued fields, where $E$ is an $m$-iteratively valued field with discrete valuations $\xi_1,\ldots,\xi_m$. Suppose that for each $i$, ${1\leqslant i\leqslant m}$, the field $E^i$ is complete with respect to $\xi_i$. Then taking the last residue fields provides a bijection
$$
\Hom^v_K(L,E)\stackrel{\sim}\longrightarrow \Hom_{K^0}(L^0,E^0)\,,
$$
where the lower index in $\Hom^v$ denotes a common subfield such that the morphisms under consideration are identical on this subfield.
\end{lemma}
\begin{proof}
The proof is by induction on $m+n$. The case $m=n=m+n=0$ is trivial.

Let $\nu_1,\ldots,\nu_n$ and $\mu_1,\ldots,\mu_n$ be the sequences of discrete valuations associated with the $n$-iteratively valued fields $K$ and $L$, respectively.

First, suppose that $\xi_m$ is trivial on $K$. Then we obtain an extension of iteratively valued fields $K\subset E^{m-1}$. Since the extension of fields $K\subset L$ is algebraic, the discrete valuation~$\xi_m$ is trivial on $L$ as well. This defines a map
$$
\alpha\;:\;\Hom^v_K(L,E)\longrightarrow \Hom^v_K(L,E^{m-1})\,.
$$
Since $E$ is complete with respect to $\xi_m$, by Hensel's lemma, the separable closure of~$K$ in~$E$ is sent isomorphically to the separable closure of $K$ in $E^{m-1}$ by the map $\Oc_E\to E^{m-1}$. This implies that the map $\alpha$ is a bijection. Finally, by the inductive hypothesis, we also have the bijection
$$
\Hom^v_K(L,E^{m-1})\stackrel{\sim}\longrightarrow\Hom_{K^0}(L^0,E^0)\,.
$$

Now suppose that $\xi_m|_K=e\cdot\nu_n$, where $e>0$. Again, since $\mu_n|_K=\nu_n$, for any extension in $\Hom^v_K(L,E)$, we have $\xi_m|_L=e\cdot \mu_n$. Since $E$ is complete with respect to $\xi_m$, we have a bijection
$$
\Hom^v_K(L,E)\stackrel{\sim}\longrightarrow\Hom^v_{\widehat{K}}(\widehat{L},E)\,,
$$
where $\widehat{K}$ and $\widehat{L}$ are completions of $K$ and $L$ with respect to $\nu_n$ and $\mu_n$, respectively. The extension of iteratively valued fields $\widehat{K}\subset\widehat{L}$ is unramified. Indeed, the only condition to be checked is separability, which is standard and is implied by the surjective morphism ${L\otimes_K \widehat{K}\to \widehat{L}}$ from a separable $\widehat{K}$-algebra. By a well-known property of unramified extensions of complete fields with one discrete valuation, we have a bijection
$$
\Hom^v_{\widehat{K}}(\widehat{L},E)\stackrel{\sim}\longrightarrow\Hom^v_{K^{n-1}}(L^{n-1},E^{m-1})\,.
$$
Together with the inductive hypothesis, this gives the bijection
$$
\Hom^v_{K^{n-1}}(L^{n-1},E^{m-1})\stackrel{\sim}\longrightarrow\Hom_{K^{0}}(L^{0},E^{0})\,,
$$
this proves the lemma.
\end{proof}

\begin{corollary}\label{cor:unramified}
Let $K\subset L$ be an unramified extension of $n$-iteratively valued fields and let~$E$ be an $m$-iteratively valued field with discrete valuations $\xi_1,\ldots,\xi_m$. Suppose that for each~$i$, ${1\leqslant i\leqslant m}$, the field $E^i$ is complete with respect to $\xi_i$. Then there is a canonical bijection
$$
\Hom^v(L,E)\stackrel{\sim}\longrightarrow \Hom(L^0,E^0)\times_{\Hom(K^0,E^0)}\Hom^v(K,E)\,,
$$
where the map to the second factor is given by restriction.
\end{corollary}

\subsection{Completion of iteratively valued fields}\label{subsec:completion}

\begin{definition}
Given an iteratively valued field $K$ over $k$, its {\it completion} $K^c$ is the value at~$K$ of a partial left adjoint to the natural functor from the category of higher local fields over~$k$ to the category of iteratively valued fields over~$k$ introduced in Remark~\ref{remark:itervshigherlocal}(i), whenever the partial left adjoint is defined at $K$.
\end{definition}

Explicitly, the completion $K^c$ is a higher local field over $k$ uniquely characterized by bijections for all higher local fields $E$
$$
\Hom_k^v(K,E)\stackrel{\sim}\longrightarrow\Hom_k^c(K^c,E)\,,
$$
which are functorial with respect to $E$.

By adjunction, we have a natural extension of iteratively valued fields $K\subset K^c$, whenever~$K^c$ exists. An extension of iteratively valued fields $K\subset L$ induces a continuous extension of their completions $K^c\subset L^c$ whenever they exist.
However, it follows from Remark~\ref{remark:itervshigherlocal}(ii) that for $n\geqslant 2$, the identity embedding of an $n$-dimensional local field does not satisfy the universal property of a completion in general.

%\medskip

%By Remark~\ref{remark:itervshigherlocal}(i), the completion of $k(t_1,\ldots,t_n)$ exists and is isomorphic to %${\LL^n(k)=k((t_1))\ldots((t_n))}$. A generalization is given by the next proposition, whose proof is essentially by reduction to this example.

\begin{proposition}\label{prop:completion}
For any $n$-iteratively valued field $K$ over $k$ of geometric type, the completion $K^c$ exists and is an $n$-dimensional local field over $k$. Moreover, for any system of local parameters $(t_1,\ldots,t_n)$ in $K$, there is a unique isomorphism of higher local fields ${K^c\simeq K^0((t_1))\ldots((t_n))}$ such that the corresponding extension of fields ${K\subset K^0((t_1))\ldots((t_n))}$ induces the identity map on the subfield $k(t_1,\ldots,t_n)$ and the identity map on the last residue field $K^0$.
\end{proposition}
\begin{proof}
Let $(t_1,\ldots,t_n)$ be a system of local parameters in~$K$. By Lemma~\ref{lemma-Osipov}, the extension of iteratively valued fields $k(t_1,\ldots,t_n)\subset K$ is unramified and the field $K^0$ is a finite separable extension of $k$.

Let $E$ be an $m$-dimensional higher local field over~$k$. By Corollary~\ref{cor:unramified} applied to the unramified extension ${k(t_1,\ldots,t_n)\subset K}$, we have a canonical bijection
$$
\Hom^v_k(K,E)\stackrel{\sim}\longrightarrow \Hom_k(K^0,E^0)\times\Hom^v_k\big(k(t_1,\ldots,t_n),E\big)\,.
$$
By Corollary~\ref{cor:HomHH}, we have a bijection $\Hom^v_k\big(k(t_1,\ldots,t_n),E\big)\stackrel{\sim}\longrightarrow\HH_{n}(E)$.
By Proposition~\ref{prop:cont}(i), we obtain
$$
\Hom_k(K^0,E^0)\times \HH_{n}(E)\stackrel{\sim}\longrightarrow\Hom^c_k\big(K^0((t_1))\ldots((t_n)),E\big)\,.
$$
Altogether, this implies the bijection
$$
\Hom^v_k(K,E)\stackrel{\sim}\longrightarrow \Hom^c_k\big(K^0((t_1))\ldots((t_n)),E\big)\,.
$$
Note that it is functorial with respect to $E$. Thus, the completion of $K$ exists and is canonically isomorphic to~$K^0((t_1))\ldots((t_n))$.
\end{proof}

We will need one more result on completions.

\begin{lemma}\label{lem:diffcompl}
For any $n$-iteratively valued field $K$ over $k$ of geometric type, the natural extension of fields $K\subset K^c$ induces an isomorphism $\widetilde{T}_{K^c}\stackrel{\sim}\longrightarrow K^c\otimes_K T_{K}$, where $T_K$ denotes the $K$-vector space of all $k$-linear derivations on~$K$.
\end{lemma}
\begin{proof}
Let $(t_1,\ldots,t_n)$ be a system of local parameters in $K$. By Proposition~\ref{prop:completion}, we have the isomorphism $K^c\simeq K^0((t_1))\ldots((t_n))$ of higher local fields over $k$, which gives an isomorphism
$$
\mbox{$\widetilde{T}_{K^c}\stackrel{\sim}\longrightarrow\bigoplus\limits_{i=1}^nK^c\cdot\partial_{t_i}\,,\quad \partial\longmapsto \sum\limits_{i=1}^n\partial(t_i)\partial_{t_i}\,.$}
$$
Since $K$ is finitely generated over $k$, we have a natural isomorphism
$$
K^c\otimes_K T_{K}\stackrel{\sim}\longrightarrow \Der_k(K,K^c)\,.
$$
By Lemma~\ref{lemma-Osipov}, the extension of fields $k(t_1,\ldots,t_n)\subset K$ is separable, which gives an isomorphism
$$
\Der_{k}(K,K^c)\stackrel{\sim}\longrightarrow \Der_{k}\big(k(t_1,\ldots,t_n),K^c\big)\,.
$$
Clearly, the latter is isomorphic to $\bigoplus\limits_{i=1}^nK^c\cdot\partial_{t_i}$, which proves the lemma.
\end{proof}

Thus, Lemma~\ref{lem:diffcompl} claims that $K^c$ has a natural structure of a strict differential algebra over $(K,T_K)$ (see Definition~\ref{def:strictalgebra}).

\medskip

Here are some applications of Proposition~\ref{prop:completion}.

\begin{remark}\label{rem:residueflag}
Let $\Phi$ be a branch of a complete flag on an irreducible variety $X$ over a perfect field $k$. By Example~\ref{examp:multivalued}(i), we have an $n$-iteratively valued field structure on the field $k(X)$, which is of geometric type. By Proposition~\ref{prop:completion}, there exists a completion $k(X)_{\Phi}$, which is an $n$-dimensional local field over $k$ together with an extension of iteratively valued fields $k(X)\subset k(X)_{\Phi}$. In turn, this gives the residue map along the branch of a complete flag $\Phi$ defined as the composition
$$
\res_{\Phi}\;:\;\Omega^n_{k(X)}\longrightarrow \Omega^n_{k(X)_{\Phi}}\longrightarrow \widetilde{\Omega}^n_{k(X)_{\Phi}}\longrightarrow k\,,
$$
where the last map is the residue map associated with the $n$-dimensional local field $k(X)_{\Phi}$.
\end{remark}

\begin{remark}\label{rem:embedcompletions}
Given a dominant morphism of irreducible varieties $f\colon X\to Y$ over a perfect field $k$ and a morphism of branches of complete flags from $\Phi$ on $X$ to $\Psi$ on $Y$, we obtain an extension of iteratively valued fields of geometric type $k(Y)\subset k(X)$ and then, by functoriality of completion, a continuous extension $k(Y)_{\Psi}\subset k(X)_{\Phi}$ of higher local fields over $k$.
\end{remark}

\section{Direct image map for higher local fields}

\subsection{Auxiliary technicalities}\label{subsec:techdirectimage}

Let $E$ be an $n$-dimensional local field over~$k$. Recall that we have defined in formula~\eqref{eq:respair} the residue pairing $\langle\cdot,\cdot\rangle_E$ on continuous differential forms.

By definition, we put $\widetilde{\Omega}^{i}_E=0$ for $i<0$ or $i>n$.

\begin{lemma}\label{lemma:respair}
For all $i,j\geqslant 0$, $\alpha\in\widetilde{\Omega}^{i-1}_E$, $\beta\in\widetilde{\Omega}^{i+1}_E$, %$\omega\in\widetilde{\Omega}^{i}_E$,
$\omega_1\in\widetilde{\Omega}^{j}_E$, $\omega_2\in\widetilde{\Omega}^{i-j}_E$, $\eta\in\widetilde{\Omega}^{n-i}_E$, and $\partial\in\widetilde{T}_E$, there are equalities
$$
\langle d\alpha,\eta\rangle_E=(-1)^{i}\langle\alpha,d\eta\rangle_E\,,\quad
\langle \iota_{\partial}\beta,\eta\rangle_E=(-1)^{i}\langle\beta,\iota_{\partial}\eta\rangle_E\,,
$$
$$
%\langle L_{\partial}\omega,\eta\rangle_E=-\langle\omega,L_{\partial}\eta\rangle_E\,,\quad
\langle \omega_1\wedge\omega_2,\eta\rangle_E=\langle \omega_1,\omega_2\wedge\eta\rangle_E\,.
$$
\end{lemma}
\begin{proof}
The assertions for $d$ and $\iota_{\partial}$ follow from the identities
$$
d(\alpha\wedge\eta)=d\alpha\wedge\eta+(-1)^{i-1}\alpha\wedge d\eta\,,\quad \iota_{\partial}(\beta\wedge\eta)=\iota_{\partial}\beta\wedge\eta+(-1)^{i+1}\beta\wedge \iota_{\partial}\eta\,,
$$
the fact that $\res_E$ vanishes on exact top forms, and that $\beta\wedge\eta=0$. % The assertion for~$L_{\partial}$ follows directly from the assertions for $d$ and $\iota_{\partial}$.
The last assertion in the lemma is obvious.
\end{proof}

The residue pairing defines a morphism of graded $k$-vector spaces
$$
\rho\;:\;\widetilde{\Omega}^{\bullet}_E[n]\longrightarrow \Hom^c_k(\widetilde{\Omega}^{\bullet}_E,k)\,,\quad \omega\longmapsto\big(\eta\mapsto \langle\omega,\eta\rangle_E\big)\,.
$$

\begin{remark}\label{rem:propsofrho}
An equivalent formulation of Lemma~\ref{lemma:respair} is that $\rho$ satisfies the following properties:
\begin{itemize}
\item[(i)]
$\rho$ is a morphism of complexes with respect to the shifted de Rham differential $d$ on the domain (which equals $(-1)^n d$) and the differential on the codomain induced by $d$, which equals $(-1)^{i-1}d^{\vee}$ in degree $i$, i.e., the following diagram commutes for any~$i\geqslant 0$:
$$
\begin{CD}
(\widetilde{\Omega}^{\bullet}_E[n])^{-i}=\widetilde{\Omega}^{n-i}_E @>(-1)^n d>> (\widetilde{\Omega}^{\bullet}_E[n])^{-i+1}=\widetilde{\Omega}^{n-i+1}_E\\
@V \rho VV @V \rho VV \\
\Hom^c_k(\widetilde{\Omega}^{\bullet}_E,k)^{-i}=\Hom^c_k(\widetilde{\Omega}^i_E,k) @> (-1)^{-i+1} d^{\vee}>> \Hom^c_k(\widetilde{\Omega}^{\bullet}_E,k)^{-i+1}=\Hom^c_k(\widetilde{\Omega}^{i-1}_E,k)\,;
\end{CD}
$$
\item[(ii)]
similarly, $\rho$ is a morphism of complexes with respect to the differentials on the domain and the codomain induced by the interior product $\iota_{\partial}$ on $\widetilde{\Omega}^{\bullet}_E$;
\item[(iii)]
$\rho$ is a morphism of right modules over $\widetilde{\Omega}^{\bullet}_E$, where the module structure on the codomain is induced by the natural left module structure on $\widetilde{\Omega}^{\bullet}_E$.
\end{itemize}
\end{remark}

\medskip

For the rest of the section, let $E\to F$ be a continuous morphism from a $d$-dimensional local field $E$ over $k$ to an \mbox{$n$-dimensional} local field $F$ over $k$. In order to keep a geometric intuition, consider the corresponding morphism of schemes
$$
\pi\;:\;\Spec(F)\longrightarrow\Spec(E)
$$
and thus denote the initial morphism of higher local fields by $\pi^*\colon E\to F$.

The restriction to~$E$ of a derivation in~$\widetilde{T}_F$, see Notation~\ref{not:contdiffandforms}, gives a continuous \mbox{$k'$-linear} derivation from $E$ to~$F$, where $k'$ is the algebraic closure of $k$ in $E$. Such derivation is uniquely determined by its values on~$t_1,\ldots,t_d$, where we consider an isomorphism ${E\simeq k'((t_1))\ldots((t_d))}$ of higher local fields over $k$. It follows that restriction of derivations defines an $F$-linear map
$$
d\pi\;:\;\widetilde{T}_F\longrightarrow F\otimes_E \widetilde{T}_E\,.
$$
We obtain an $E$-linear map $\pi^*\colon \widetilde{\Omega}_E^1\to \widetilde{\Omega}^1_F$, which is a composition of the extension of scalars map $\widetilde{\Omega}_E^1\to F\otimes_E\widetilde{\Omega}_E^1$ and the $E$-linear map ${F\otimes_E\widetilde{\Omega}_E^1\to \widetilde{\Omega}_F^1}$, which is the dual to $d\pi$. This defines a morphism of continuous de Rham dg-algebras
$$
\pi^*\;:\;\widetilde{\Omega}_E^{\bullet}\longrightarrow \widetilde{\Omega}_F^{\bullet}\,.
$$

\begin{lemma}\label{lem:commwithintprod}
Let $\partial\in \widetilde{T}_E$ and $\delta\in \widetilde{T}_F$ be such that $(d\pi)(\delta)=1\otimes\partial$. Then $\pi^*\colon\widetilde{\Omega}_E^{\bullet}\to \widetilde{\Omega}_F^{\bullet}$ is a morphism of complexes with respect to the differentials on the domain and the codomain induced by $\iota_{\partial}$ and $\iota_{\delta}$, respectively.
\end{lemma}
\begin{proof}
Clearly, the extension of scalars map $\widetilde{\Omega}_E^{\bullet}\to F\otimes_E\widetilde{\Omega}_E^{\bullet}$ is a morphism of complexes, where we consider the differentials on the domain and the codomain given by $\iota_{\partial}$ and $1\otimes \iota_{\partial}$, respectively.

The map ${\Lambda^{\bullet}\widetilde{T}_F\to F\otimes_E \Lambda^{\bullet}\widetilde{T}_E}$ induced by $d\pi$ is a morphism of graded algebras. This implies that the dual map $F\otimes_E\widetilde{\Omega}_E^{\bullet}\to \widetilde{\Omega}_F^{\bullet}$ is a morphism of complexes, where we consider the differentials on the domain and the codomain given by $\iota_{(d\pi)(\delta)}$ and $\iota_{\delta}$, respectively.

Finally, since $(d\pi)(\delta)=1\otimes \partial$, we have $\iota_{(d\pi)(\delta)}=1\otimes \iota_{\partial}$.
\end{proof}

Note that the morphism of graded $k$-vector spaces $\pi^*$ is continuous with respect to the topologies on $\widetilde{\Omega}^{\bullet}_E$ and $\widetilde{\Omega}^{\bullet}_F$ defined by the topologies on $E$ and $F$, respectively. Therefore, $\pi^*$ induces the dual morphism of graded $k$-vector spaces
$$
(\pi^*)^{\vee}\;:\;\Hom^c_k(\widetilde{\Omega}^{\bullet}_F,k)\longrightarrow \Hom^c_k(\widetilde{\Omega}^{\bullet}_E,k)\,.
$$

\begin{remark}\label{rem:propsofpidual}
We see that $(\pi^*)^{\vee}$ satisfies the following properties (cf. Remark~\ref{rem:propsofrho}):
\begin{itemize}
\item[(i)]
it is a morphism of complexes with respect to the differentials on the domain and the codomain induced by $d$;
\item[(ii)]
it is a morphism of complexes with respect to the differentials on the domain and the codomain induced by $\iota_{\delta}$ and $\iota_{\partial}$ by Lemma~\ref{lem:commwithintprod};
\item[(iii)]
it is a morphism of right modules over $\widetilde{\Omega}^{\bullet}_E$, where the module structures on the domain and the codomain are induced by the natural left module structures on $\widetilde{\Omega}^{\bullet}_F$ and $\widetilde{\Omega}^{\bullet}_E$, respectively.
\end{itemize}
\end{remark}

\subsection{Direct image of continuous differential forms}

In addition, suppose that $k$ is perfect. Then the morphisms $\rho$ of graded \mbox{$k$-vector} spaces for $E$ and $F$ are isomorphisms, see Remark~\ref{remark:perfectpairing}. The morphism of graded $k$-vector spaces~${(\pi^*)^{\vee}}$ corresponds to a morphism of graded $k$-vector spaces
$$
\pi_*\;:\;\widetilde{\Omega}_F^{\bullet}[n-d]\longrightarrow \widetilde{\Omega}_E^{\bullet}\,,
$$
which we call a {\it direct image map} on continuous differential forms. Explicitly, given $\omega\in\widetilde{\Omega}^i_F$, the element $\pi_*\omega\in\widetilde{\Omega}_E^{i-(n-d)}$ is determined uniquely by the condition
\begin{equation}\label{eq:directimageformula}
{\res_E(\pi_*\omega\wedge\eta)=\res_F(\omega\wedge\pi^*\eta)}
\end{equation}
for all $\eta\in\widetilde{\Omega}^{n-i}_E$.

Let $\partial\in\widetilde{T}_E$ and $\delta\in\widetilde{T}_F$ be such that ${(d\pi)(\delta)=1\otimes\partial}$, as above.

\begin{proposition}\label{prop:directimage}
The direct image map $\pi_*$ satisfies the following properties:
\begin{itemize}
\item[(i)]
it is a morphism of complexes with respect to the differentials on the domain and the codomain induced by $d$, i.e., for any $\alpha\in\widetilde{\Omega}^{i-1}_{F}$, we have
$$
d(\pi_*\alpha)=(-1)^{n-d}\pi_*(d\alpha)\,;
$$
\item[(ii)]
it is a morphism of complexes with respect to the differentials on the domain and the codomain induced by $\iota_{\delta}$ and $\iota_{\partial}$, i.e., for any ${\beta\in\widetilde{\Omega}^{i+1}_{F}}$, we have
$$
\iota_{\partial}(\pi_*\beta)=(-1)^{n-d}\pi_*(\iota_{\delta}\beta)\,;
$$
\item[(iii)]
it is a morphism of right modules over $\widetilde{\Omega}^{\bullet}_E$, i.e., for all $\omega\in\widetilde{\Omega}^i_F$ and $\eta\in\widetilde{\Omega}^j_E$, we have
$$
\pi_*\omega\wedge\eta=\pi_*(\omega\wedge\pi^*\eta)\,.
$$
\end{itemize}
\end{proposition}
\begin{proof}
This follows directly from Remarks~\ref{rem:propsofrho} and~\ref{rem:propsofpidual}.
\end{proof}

Here are explicit examples of the direct image map on continuous forms. Note that we will not use the formula in Example~\ref{examp:directimage}(iii), it is given just for the sake of completeness.

\begin{example}\label{examp:directimage}
\hspace{0cm}
\begin{itemize}
\item[(i)]
Suppose that $d=1$, $E=k((t))$, $F=k((x_1))\ldots((x_{n}))$, and $\pi^*t=x_r$ for $r$, where $1\leqslant r\leqslant n$. Let
$$
\mbox{$\omega=\sum\limits_{l\in\Z^n}a_lx^l\,\frac{dx_1}{x_1}\wedge\ldots\wedge\frac{dx_n}{x_n}$}\,.
$$
Then we have
$$
\mbox{$\pi_*\omega=\sum\limits_{i\in\Z}a_{l(i)}t^i\,\frac{dt}{t}\in k((t))dt\,,$}
$$
where $l(i)=(0,\ldots,0,i,0,\ldots,0)$ with $i$ being in the $r$-th place. Indeed, by formula~\eqref{eq:directimageformula}, the coefficient in $\pi_*\omega$ at $t^i\frac{dt}{t}$ is equal to
$$
\res_{E}(\pi_*\omega\cdot t^{-i})=\res_{F}\big(\omega\cdot \pi^*(t^{-i})\big)=\res_F(\omega\cdot x_r^{-i})=a_{l(i)}\,.
$$
Thus, the series $\sum\limits_{i\in\Z}a_{l(i)}t^i$ is obtained as the constant term of $\sum\limits_{l\in\Z^n}a_lx^l$ with respect to the variables ${x_1,\ldots,x_{r-1},x_{r+1},\ldots,x_n}$ after we replace $x_r$ by $t$. When $n=2$, we recover the direct image map on continuous differential forms defined and investigated by~D.\,V.\,Osipov in~\cite{OsiMat}.
\item[(ii)]
Suppose that $E=k((t_1))\ldots((t_d))$. For $1\leqslant i\leqslant d$, put $f_i=\pi^*t_i$. As in part~(i), it follows from formula~\eqref{eq:directimageformula} that for any $\omega\in\widetilde{\Omega}^n_F$, we have
$$
\mbox{$\pi_*\omega=\sum\limits_{l\in\Z^d}\res_F(f^{-l}\omega)\,t^l\,\frac{dt}{t}$}\,,
$$
where $f^l=f_1^{l_1}\ldots f_d^{l_d}$ for any $l=(l_1,\ldots,l_d)\in\Z^d$ and ${\frac{dt}{t}=\frac{dt_1}{t_1}\wedge\ldots\wedge\frac{dt_d}{t_d}}$.
\item[(iii)]
In general, choose systems of local parameters $t_1,\ldots,t_d\in E$ and $x_1,\ldots,x_n\in F$. This defines a discrete valuation ${\nu\colon F^*\to \Z^n}$ of rank $n$. According to a usual convention, for any $f\in F^*$, the rank-one discrete valuation $\nu_{x_n}(f)$ is the last coordinate of $\nu(f)$. The matrix $M=\big(\nu(\pi^*t_1),\ldots,\nu(\pi^*t_d)\big)$ of size $n\times d$ is in column echelon form with positive leading entries~\cite[Theor.\,4.7, Lem.\,4.1]{GO}. For each $i$, $1\leqslant i\leqslant d$, let $m_{i}$ be the leading entry of $M$ in the $i$-th column and let $p_i$ be its row index. Put
$$
\mbox{$m=m_1\ldots m_d>0\,,\quad \Sigma=\{1,\ldots,n\}\smallsetminus \{p_1,\ldots,p_d\}\,,\quad {\xi=\bigwedge\limits_{j\in \Sigma}\frac{dx_j}{x_j}}\in\widetilde{\Omega}^{n-d}_F$}\,.
$$
It follows from~\cite[Prop.\,5.3]{GO} (see also~\cite[Prop.\,8.4]{GOSbMath}) that for any $\eta\in\widetilde{\Omega}^d_E$, we have
\begin{equation}\label{eq:formulaold}
\pm m[F^0:E^0]\res_E(\eta)=\res_F(\xi\wedge\pi^*\eta)\,,
\end{equation}
where, for simplicity, we do not specify the sign in the left hand side, though it can be described explicitly. It follows from formulas~\eqref{eq:directimageformula} and~\eqref{eq:formulaold} that ${\pi_*(\xi)=\pm m [F^0:E^0]}$.
\end{itemize}
\end{example}

\subsection{Relative de Rham cohomology for extensions of higher local fields}

We continue to assume that $k$ is perfect and, in addition, we suppose that the $F$-linear map ${d\pi\colon \widetilde{T}_F\to F\otimes_E\widetilde{T}_E}$ is surjective.

\begin{remark}
If $\charr(k)=0$, then the map $d\pi$ is surjective. Indeed, the dual $F$-linear map $F\otimes_E\widetilde\Omega^1_E\to \widetilde\Omega^1_F$ induces the map between the $d$-th wedge powers $F\otimes_E\widetilde{\Omega}^d_E\to \widetilde{\Omega}^d_F$, ${1\otimes\eta\mapsto \pi^*\eta}$. Since the domain of the latter map is a one-dimensional $F$-vector space, it is non-zero by formula~\eqref{eq:formulaold} and because $\charr(k)=0$. Hence, this map is injective. This implies injectivity of the map ${F\otimes_E\widetilde\Omega^1_E\to \widetilde\Omega^1_F}$, which is equivalent to the required surjectivity of $d\pi$.
\end{remark}

As in Subsection~\ref{subsec:relforms}, we define continuous relative differential forms $\widetilde{\Omega}^1_{F/E}$ as the cokernel of the injective $F$-linear map $F\otimes_E\widetilde{\Omega}^1_E\to \widetilde{\Omega}^1_F$, we put $\widetilde{\Omega}^i_{F/E}=\Lambda^i_F \widetilde{\Omega}^1_{F/E}$, where $i\geqslant 0$, and we define continuous relative de Rham cohomology $\widetilde{H}^i_{dR}(F/E)$ as cohomology of the continuous relative de Rham complex $\widetilde{\Omega}^{\bullet}_{F/E}$.

As in Subsection~\ref{subsec:GM}, the $E$-vector spaces $\widetilde{H}^i_{dR}(F/E)$, $i\geqslant 0$, have a canonical structure of a differential module over $(E,\widetilde{T}_E)$. The construction is the same as that of the Gauss--Manin connection in the geometric case and formula~\eqref{eq:GMconn} holds true as well.

\begin{proposition}\label{prop:directimageGM}
One has a well-defined morphism of differential modules over $(E,\widetilde{T}_E)$
$$
\Upsilon_{F/E}\;:\;\widetilde{H}^{n-d}_{dR}(F/E)\longrightarrow E\,,\quad [\alpha]\longmapsto \pi_*(\alpha)\,,
$$
where $\alpha\in\widetilde{\Omega}^{n-d}_F$ is such that $d\alpha\in\widetilde{\Omega}^{n-d}_F\wedge\pi^*\widetilde{\Omega}^1_E$.
\end{proposition}
\begin{proof}
Note that $\widetilde{H}^{n-d}_{dR}(F/E)$ is the quotient of a subgroup in $\widetilde{\Omega}^{n-d}_F$ by the subgroups ${d\,\widetilde{\Omega}^{n-d-1}_F}$ and ${\widetilde{\Omega}^{n-d-1}_F\wedge \pi^*\widetilde{\Omega}^1_E}$. By Proposition~\ref{prop:directimage}, for all ${\beta,\beta'\in \widetilde{\Omega}^{n-d-1}_F}$ and $\eta\in\widetilde{\Omega}^1_{E}$ we have
$$
\pi_*(d\beta)=(-1)^{n-d}d(\pi_*\beta)=0\,,\quad \pi_*(\beta'\wedge\pi^*\eta)=\pi_*\beta'\wedge\eta=0\,,
$$
because $\pi_*$ vanishes on forms of degrees less than $n-d$. Thus, $\Upsilon_{F/E}$ is a well-defined $E$-linear map.

Let $\alpha$ be as in the statement of the proposition. Let $\partial\in\widetilde{T}_E$ and $\delta\in\widetilde{T}_F$ be such that ${(d\pi)(\delta)=1\otimes\partial}$. By an analogue of formula~\eqref{eq:GMconn}, the same identity holds true in our context: ${\partial[\alpha]=[\iota_{\delta}(d\alpha)]}$. Thus, by Proposition~\ref{prop:directimage} again, we have:
$$
\Upsilon_{F/E}(\partial[\alpha])=\pi_*\big(\iota_{\delta}(d\alpha)\big)=(-1)^{n-d}\iota_{\partial}\big(\pi_*(d\alpha)\big)=
$$
$$
=(-1)^{n-d}(-1)^{n-d}\iota_{\partial}\,d(\pi_*\alpha)=\partial(\pi_*\alpha)=\partial(\Upsilon_{F/E}[\alpha])\,.
$$
This proves the proposition.
\end{proof}

\section{Main results}

\subsection{General case}

Suppose that $\charr(k)=0$. Let $\pi\colon X\to B$ be a dominant morphism between irreducible varieties over $k$ of dimensions $n$ and $d$, respectively. Suppose we are also given a compatible morphism of branches of complete flags from $\Phi$ on $X$ to $\Psi$ on $B$ (see Definition~\ref{def:morphismofbranches}).

We obtain a continuous extension $k(B)_{\Psi}\subset k(X)_{\Phi}$ of higher local fields over $k$, see Remark~\ref{rem:embedcompletions}. Further, $k(B)_{\Psi}$ is naturally a strict differential algebra over ${\big(k(B),T_{k(B)}\big)}$, see Definition~\ref{def:strictalgebra} and Lemma~\ref{lem:diffcompl}.

The Gauss--Manin connection defines on $H^{n-d}_{dR}\big(k(X)/k(B)\big)$ a differential module structure over $\big(k(B),T_{k(B)}\big)$, see Subsection~\ref{subsec:GM}.

\medskip

Proposition~\ref{prop:directimageGM} implies directly the following result.

\begin{theorem}\label{theor:horizontal}
The composition
$$
H^{n-d}_{dR}\big(k(X)/k(B)\big)\longrightarrow \widetilde{H}^{n-d}_{dR}\big(k(X)_{\Phi}/k(B)_{\Psi}\big)\longrightarrow k(B)_{\Psi}
$$
is a morphism of differential modules over $\big(k(B),T_{k(B)}\big)$, where the second map is equal to~${\Upsilon_{k(X)_{\Phi}/k(B)_{\Psi}}}$.
\end{theorem}

Now let us give an explicit description of the map in Theorem~\ref{theor:horizontal}. For simplicity, suppose that the residue field of the closed point in $\Psi$ coincides with $k$. Let~$(t_1,\ldots,t_d)$ be a system of local parameters in $k(B)$ with respect to~$\Psi$. We obtain a canonical isomorphism (see Proposition~\ref{prop:completion})
\begin{equation}\label{eq:local1}
k(B)_{\Psi}\stackrel{\sim}\longrightarrow k((t_1))\ldots((t_d))\,.
\end{equation}
Put
$$
\eta=dt_1\wedge\ldots\wedge dt_d\in \Omega^d_{k(B)}\,,\quad f_i=\pi^*t_i\in k(X)\,,
$$
where $1\leqslant i\leqslant d$. We obtain an isomorphism of $k(B)$-vector spaces (see Remark~\ref{remark:trivialbasecanonical}(ii))
\begin{equation}\label{eq:local2}
H^{n-d}_{dR}\big(k(X)/k(B)\big)\stackrel{\sim}\longrightarrow \Omega^n_{k(X)}/\big(\pi^*\eta\wedge d\,\Omega^{n-d-1}_{k(X)}\big)\,,\quad [\alpha]\longmapsto [\pi^*\eta\wedge\alpha]\,,
\end{equation}
The Gauss--Manin connection induces the following differential module structure over $\big(k(B),T_{k(B)}\big)$ on the right hand side of the above isomorphism (see Lemma~\ref{lem:GMonedimensional}) given by
$$
\partial_{t_i}\;:\;\Omega^n_{k(X)}/\big(\pi^*\eta\wedge d\,\Omega^{n-d-1}_{k(X)}\big)\longrightarrow \Omega^n_{k(X)}/\big(\pi^*\eta\wedge d\,\Omega^{n-d-1}_{k(X)}\big)\,,\quad [\omega]\longmapsto(-1)^{d+i}[\pi^*\eta_i\wedge d\alpha]\,,
$$
where $1\leqslant i\leqslant d$ and $\eta_i=dt_1\wedge\ldots\wedge dt_{i-1}\wedge dt_{i+1}\wedge\ldots\wedge dt_d$.

Put $f^l=f_1^{l_1}\ldots f_d^{l_d}$ for $l=(l_1,\ldots,l_d)\in\Z^d$.

\begin{proposition}\label{prop:explicitperiod}
In the notation above, the map from Theorem~\ref{theor:horizontal} corresponds under isomorphisms~\eqref{eq:local1} and~\eqref{eq:local2} to the  map
$$
H^{n-d}_{dR}\big(k(X)/k(B)\big)\stackrel{\sim}\longrightarrow \Omega^n_{k(X)}/\big(\pi^*\eta\wedge d\,\Omega^{n-d-1}_{k(X)}\big)\longrightarrow k((t_1))\ldots((t_d))\,,
$$
$$
[\alpha]\longmapsto[f_1\ldots f_d\,\omega]\longmapsto\mbox{$(-1)^{d(n-d)}\sum\limits_{l\in\Z^d}\res_{\Phi}(f^{-l}\omega)t^l\in k((t_1))\ldots((t_d))\simeq k(B)_{\Psi}$}\,,
$$
where ${\omega=\frac{df_1}{f_1}\wedge\ldots\wedge\frac{df_d}{f_d}\wedge\alpha}$.
\end{proposition}
\begin{proof}
Let $\alpha\in\Omega^{n-d}_{k(X)}$ be such that $f_1\ldots f_d\,\omega=\pi^*\eta\wedge\alpha$.
By Propositions~\ref{prop:directimageGM} and~\ref{prop:directimage}, we have
$$
{\Upsilon_{k(X)_{\Phi}/k(B)_{\Psi}}[\alpha]\,\eta=\pi_*(\alpha)\,\eta=\pi_*(\alpha\wedge \pi^*\eta)=(-1)^{d(n-d)}\pi_*(f_1\ldots f_d\,\omega)}\,.
$$
It follows from Example~\ref{examp:directimage}(ii) that the latter is equal to ${(-1)^{d(n-d)}\sum\limits_{l\in\Z^d}\res_{\Phi}(f^{-l}\omega)\,t^l\,\eta}$, which proves the proposition.
\end{proof}

Suppose, in addition, that $d=1$, i.e., $B$ is a curve with a $k$-point $b_0\in B$ on it, which corresponds to the flag $\Psi$. We have $k(B)_{\Psi}\simeq k((t))$ for a local parameter $t\in k(B)$ at $b_0$. Then $\eta=dt\in \Omega^1_{k(B)}$. Put $f=\pi^*t\in k(X)$, whence $\pi^*\eta=df\in \Omega^1_{k(X)}$.

Further, we have an isomorphism $H^{n-1}_{dR}\big(k(X)/k(B)\big)\simeq \Omega^n_{k(X)}/\big(df\wedge d\,\Omega^{n-2}_{k(X)}\big)$ and the Gauss--Manin connection on the right hand side is given by the formula ${\partial_t[\omega]=[d\alpha]}$, where ${\omega=df\wedge\alpha}$ for ${\alpha\in\Omega^{n-1}_{k(X)}}$.

For any $\omega\in\Omega^n_{k(X)}$, we have the Picard--Fuchs differential operator ${D_{[f\omega]}\in k(B)\{\partial_t\}}$ associated with the element $[f\omega]$ in the differential module $\Omega^n_{k(X)}/\big(df\wedge d\,\Omega^{n-2}_{k(X)}\big)$ over $\big(k(B),T_{k(B)}\big)$, see Definition~\ref{def:PF} and Remark~\ref{rem:dRfinitedim}.

\begin{theorem}\label{theor:onedim}
The following statements hold.
\begin{itemize}
\item[(i)]
The element
$$
\mbox{$\varphi=\sum\limits_{i\in\Z}\res_{\Phi}(f^{-i}\omega)t^i\in k((t))$}
$$
satisfies the Picard--Fuchs differential equation $D_{[f\omega]}(\varphi)=0$.
\item[(ii)]
Given a $k$-point $b\in B(k)$, suppose that $B$ is smooth at $b$, the function $t$ is regular and invertible at $b$, the form $dt$ does not vanish at $b$, and that there is an open neighborhood ${b\in U\subset B}$ such that $\pi$ is smooth on $X_U$ and $\omega\in\Omega^n_{X_U}$. Then the restriction of ${[f\omega]\in \Omega^n_{k(X)}/\big(df\wedge d\,\Omega^{n-2}_{k(X)}\big)\simeq H^{n-1}_{dR}(X_U/U)}$ to $H^{n-1}_{dR}(X_b)$ is equal to the class of the differential form ${\big((df/f)^{-1}\omega\big)|_{X_b}=\res_{X/X_b}\big(\frac{\omega}{1-t(b)f^{-1}}\big)}$.
\end{itemize}
\end{theorem}
\begin{proof}
(i) This follows directly from Theorem~\ref{theor:horizontal}, Proposition~\ref{prop:explicitperiod}, and Remark~\ref{rmk:solutionofdiffeq}.

(ii) The class $[f\omega]\in \Omega^n_{k(X)}/\big(df\wedge d\,\Omega^{n-2}_{k(X)}\big)$ corresponds under isomorphism~\eqref{eq:local2} to the class of the form ${(df)^{-1}f\omega=(df/f)^{-1}\omega\in\Omega^{n-1}_{k(X)/k(B)}}$ in $H^{n-1}_{dR}\big(k(X)/k(B)\big)$. Thus, the needed statement follows from the regularity assumptions and Corollary~\ref{cor:onedimresidue}.
\end{proof}

\begin{remark}\label{rmk:to1dimtheor}
With the notation of Theorem~\ref{theor:onedim}, suppose that $t$ is regular on $B$.
\begin{itemize}
\item[(i)]
Suppose that $\omega$ is regular on $X$. Then $\varphi\in k[[t]]$ is a formal series, because for $i<0$, the form~$f^{-i}\omega$ is regular on $X$ and all its residues vanish. This is consistent with the fact that local monodromy at $b_0$ of the differential equation $D_{[f\omega]}(\varphi)=0$ is quasi-unipotent~\cite[Theor.\,14.3]{Katz}.
\item[(ii)]
Suppose that $n\geqslant 2$, the form $\omega$ is regular on $X\smallsetminus X_{b_0}$, and $X_{b_0}$ is irreducible and normal at the closed point $X^0$ in the flag on $X$ that corresponds to $\Phi$. Then $\varphi=0$. Indeed, if $X^{n-1}\ne X_{b_0}$, then the forms $f^i\omega$, where $i\in\Z$, are regular at the generic point of~$X^{n-1}$, whence~$\res_{\Phi}(f^i\omega)=0$. If $X^{n-1}=X_{b_0}$, then normality of $X_{b_0}$ at $X^0$ implies that for any branch $\Phi'$ of a complete flag on $X$ that differs from $\Phi$ only in the divisorial part, we have $(X')^{n-1}\ne X_{b_0}$. Now it follows from Parshin reciprocity law for residues, see~\cite{Par2} and~\cite{Lom}, that $\res_{\Phi}(f^i\omega)=0$.
\end{itemize}
\end{remark}

\begin{example}
Consider the Legendre family of elliptic curves as in Example~\ref{ex:Legendre}. We slightly enlarge the base $B$ from loc.cit. in order to have singular fibers (cf. Remark~\ref{rmk:to1dimtheor}(i)). Namely, let $B=\Ab^1$ with coordinate $t$, let $X=\{y^2=x(x-1)(x-t)\}$ be a surface in $B\times\Ab^2$ with coordinates $(t,x,y)$, and let $\pi\colon X\to B$ be the projection to the first coordinate, so that $f=t$.

Let us apply Theorem~\ref{theor:onedim} to the form $\omega=\frac{dt}{t}\wedge\frac{dx}{y}\in\Omega^2_{k(X)}$. Note that the class ${[f\omega]=[dt\wedge \frac{dx}{y}]\in \Omega^2_{k(X)}/\big(dt\wedge d\,k(X)\big)}$ corresponds under isomorphism~\eqref{eq:local2} to the class $[\frac{dx}{y}]\in H^{1}_{dR}\big(k(X)/k(B)\big)$.

Consider the point $b_0=\{t=0\}\in B$ and the complete flag $P\subset C\subset X$ on $X$, where $P=(0,0,0)$ and $C=X_{b_0}$. Since $C$ is a nodal curve, there are two branches of this flag and let $\Phi=(\widetilde{P}\to \widetilde{C}\to X\stackrel{\rm id}\to X)$ be one of them, where $\widetilde{C}\to C$ is the normalization of $C$ and~$\widetilde{P}$ is a point in the preimage of $P$ in $\widetilde{C}$ (cf. Example~\ref{examp:branchflag}).

For simplicity assume that $\sqrt{-1}\in k$, so that $k(\widetilde{P})=k$. One checks directly that $(x,t)$ is a system of local parameters for the iteratively valued field structure on $k(X)$ defined by~$\Phi$. By Proposition~\ref{prop:completion}, we have an isomorphism $k(X)_{\Phi}\simeq k((x))((t))$ of two-dimensional local fields over $k$. Further, there is an equality in $k((x))((t))$
$$
y=\pm \sqrt{x(x-1)(x-t)}=\mp\sqrt{-1}x\big((1-x)(1-t/x)\big)^{1/2}\,,
$$
where the sign depends on the choice of the point $\widetilde{P}$. Therefore, there are equalities of forms
$$
f^{-i}\omega=t^{-i}\omega=\pm\sqrt{-1}\big(t^{-i}\big((1-x)(1-t/x)\big)^{-1/2}\mbox{$\frac{dx}{x}\wedge\frac{dt}{t}$}\big)\,.
$$
If $i<0$, then the form $f^{-i}\omega$ is regular at the generic point of $C$, whence the residue along $\Phi$ vanishes. If $i\geqslant 0$, then $\res_{\Phi}(f^{-i}\omega)$ equals the coefficient at $t^i$ in $\pm\sqrt{-1}\big((1-x)(1-t/x)\big)^{-1/2}$, which is $\pm\sqrt{-1}\binom{-1/2}{i}^2$.

Thus, Example~\ref{ex:Legendre} and Theorem~\ref{theor:onedim} claim that the formal series $\varphi=\sum\limits_{i\geqslant 0}\binom{-1/2}{i}^2t^i$ (we drop the non-zero scalar $\pm\sqrt{-1}$) is annihilated by the Picard--Fuchs differential operator $D_{[f\omega]}=\partial^2_t+\frac{2t-1}{t(t-1)}\partial_t+\frac{1}{4t(t-1)}$. Note that Theorem~\ref{theor:onedim} provides an explicit formula for the solution without an explicit form of the Picard--Fuchs differential operator whose direct computation is more involved, see Example~\ref{ex:Legendre}. Actually, one could use the series $\varphi$ as above in order to obtain (a right divisor of) the Picard--Fuchs differential operator as the minimal differential operator with rational coefficients that annihilates $\varphi$.
\end{example}

\subsection{Laurent polynomials case}

We will need one auxiliary result about Laurent polynomials. First, we prove an elementary fact about finite subsets of $\Z^n$.

\begin{lemma}\label{lemma:Laurent}
For any non-empty finite subset $S\subset \Z^n$ such that $S\ne \{0\}$, there is ${A\in\GL_n(\Z)}$ and $I\in \Z^n_{\geqslant 0}$ such that $AS+I\subset \Z^n_{\geqslant 0}$, $0\in AS+I$, and $I\ne 0$.
\end{lemma}
\begin{proof}
The problem is equivalent to finding $A\in\GL_n(\Z)$ and $0\ne v\in S$ such that $-Av\in\Z^n_{\geqslant 0}$ and $A(S-v)\subset \Z^n_{\geqslant 0}$; indeed, put $I=-Av$.

Denote by $\langle\cdot,\cdot\rangle$ the standard scalar product on $\Z^n$. Since $S$ is finite, there exists $v\in S$ such that $\langle v,v\rangle$ is maximal over $S$. Since $S\ne \{0\}$, we have $\langle v,v\rangle >0$. For any $p\in S$, there are inequalities
$$
\langle p,v\rangle^2\leqslant\langle p,p\rangle \langle v,v\rangle\leqslant\langle v,v\rangle^2\,.
$$
This implies that $\langle p,v\rangle \leqslant\langle v,v\rangle$ and the equality is strict unless $p=v$. Therefore, for any ${p\in S\smallsetminus \{v\}}$, we have ${\langle p-v,v\rangle<0}$.

Let $e_1\in\Z^n$ be the primitive vector such that $v=-\lambda e_1$ with $\lambda>0$. Choose any vectors $e'_2,\ldots,e'_n\in\Z^n$
completing $e_1$ to a basis. Put $e_i=e'_i+Ne_1$, where $2\leqslant i\leqslant n$ and~$N$ is a natural number that we will choose large enough. Note that $(e_1,\ldots,e_n)$ is also a basis in~$\Z^n$. Let $A\in\GL_n(\Z)$ be such that $Au=\big(\langle u,e_1\rangle,\ldots,\langle u,e_n\rangle\big)$ for any $u\in\Z^n$.

We claim that $A$ and $v$ satisfy the conditions above. Indeed, there are inequalities
$$
\langle v,e_1\rangle=-\lambda^{-1}\langle v,v\rangle<0\quad\mbox{and}\quad  \langle v,e_i\rangle=\langle v, e'_i\rangle+N\langle v,e_1\rangle<0\,,\quad 2\leqslant i\leqslant n\,.
$$
Thus, $-Av\in\Z^n_{\geqslant 0}$. Since $S$ is finite, we can take $N$ large enough such that for any $p\in S\smallsetminus \{v\}$,
there are inequalities
$$
\langle p-v,e_1\rangle=-\lambda^{-1}\langle p-v,v\rangle>0\quad\mbox{and}\quad \langle p-v,e_i\rangle=\langle p-v, e'_i\rangle+N\langle p-v,e_1\rangle>0\,,\quad 2\leqslant i\leqslant n\,.
$$
Thus, $A(S-v)\subset \Z^n_{\geqslant 0}$. This proves the lemma.
\end{proof}

\begin{corollary}\label{corol:Laurent}
For any $h\in k[z_1^{\pm 1},\ldots,z_n^{\pm 1}]\smallsetminus k$, there is a monomial change of coordinates
${z'_i=\prod\limits_{j=1}^n z_j^{a_{ij}}}$ with ${(a_{ij})\in \GL_n(\ZZ)}$ such that $h(z')=g/z^I$, where $g\in k[z_1,\ldots,z_n]$ and $I\in \ZZ_{\geqslant 0}^n$ satisfy $g(0)\ne 0$ and $I\ne 0$. Here, as usual, we put $z^I=z_1^{I_1}\ldots z_n^{I_n}$.
\end{corollary}
\begin{proof}
Let $S\subset \ZZ^n$ be the support of $h$. Since $h$ is not constant, we have $S\ne \{0\}$. Now apply Lemma~\ref{lemma:Laurent} and put $(a_{ij})=A^T$.
\end{proof}

Suppose that $\charr(k)=0$. Let $T=\GG_m^n$ be the \mbox{$n$-dimensional} torus over $k$. Choose coordinates $z_1,\ldots,z_n$ on $T$ so that ${\Oc_T\simeq k[z_1^{\pm 1},\ldots,z_n^{\pm 1}]}$. A regular function $h\in \Oc_T\smallsetminus k$ defines a dominant morphism $h\colon T\to\Ab^1$, i.e., for a natural coordinate $s$ on $\Ab^1$, its pull-back to $T$ equals $h$. Let $t=s^{-1}$ be the coordinate on $\Ab^1$ ``at infinity'', i.e., the pull-back of $t$ equals $f=h^{-1}\in k(T)$. Put $\omega=\frac{dz_1}{z_1}\wedge\ldots\wedge\frac{dz_n}{z_n}$.

Let $U\subset \Ab^1$ be a non-empty open subset such that $0\notin U$ and for $T_U=h^{-1}(U)$, the morphism $h\colon T_U\to U$ is smooth. By Remark~\ref{remark:trivialbasecanonical}(i) and Corollary~\ref{cor:onedimresidue}, there exists $\alpha\in \Omega^{n-1}_{T_U}$ such that $-\frac{dh}{h}\wedge\alpha=\frac{df}{f}\wedge\alpha=\omega$. By Corollary~\ref{cor:onedimresidue}, for any $b\in U$, we have
$$
\mbox{$\alpha|_{T_b}=\res_{T/T_b}\big(\frac{\omega}{1-t(b)h}\big)\in \Omega^{n-1}_{T_b}$}\,,
$$
where $T_b=h^{-1}(b)$. Let $D\in k(t)\{\partial_t\}$ be the Picard--Fuchs differential operator associated with the class ${[\alpha]\in H^{n-1}_{dR}\big(k(T)/k(t)\big)}$, where we consider $H^{n-1}_{dR}\big(k(T)/k(t)\big)$ as a differential module over $\big(k(t),k(t)\cdot\partial_t\big)$.

\begin{theorem}\label{thm:Laurentpolyn}
The series $\varphi=\sum\limits_{i\geqslant 0}\CT(h^i)t^i\in k[[t]]$ satisfies $D(\varphi)=0$.
\end{theorem}
\begin{proof}
A monomial change of coordinates $z_1,\ldots,z_n$ changes the form $\omega$ only by sign, because matrices in~$\GL_n(\ZZ)$ have determinant~$\pm 1$. Therefore, under such change of variables the differential operator $D$ is preserved. Besides, a monomial change of coordinates does not change constant terms of Laurent polynomials, because matrices in $\GL_n(\ZZ)$ fix the origin. We see that the statement of the theorem does not change under monomial changes of coordinates.

By Corollary~\ref{corol:Laurent}, after a monomial change of coordinates we obtain $h=g/z^I$, where $g\in k[z_1,\ldots,z_n]$ and $I\in \ZZ_{\geqslant 0}^n$ satisfy $g(0)\ne 0$ and $I\ne 0$, which we assume from now on.

Put $X=\Ab^n\smallsetminus \{g=0\}$ and let $B$ be $\Ab^1$ with coordinate $t$. The function $f=z^I/g\in \Oc_X\smallsetminus k$ defines a dominant morphism $\pi\colon X\to B$ such that $f=\pi^*t=h^{-1}$. We have a commutative diagram:
$$
\begin{tikzcd}
X\arrow[r, dashed, "\sim"] \arrow[d, "\pi"] & T \arrow[d, "h"] \\
B \arrow[r, dashed, "\sim"] & \Ab^1_s\,,
\end{tikzcd}
$$
where the top birational isomorphism is given by the natural isomorphism
$$
X\smallsetminus\{z_1\cdot\ldots\cdot z_n=0\}\simeq T\smallsetminus\{g=0\}
$$
and the bottom birational isomorphism is given by $t=s^{-1}$.

Since $g(0)\ne 0$, we have $0\in X$.
Let $\Phi=(X^0\subset\ldots\subset X^n=X)$ be the complete flag, where ${X^i=\{z_{i+1}=\ldots=z_{n}=0\}\cap X}$ for $0\leqslant i\leqslant n-1$. In particular, we have $X^0=\{0\}$. Note that all terms $X^i$ are smooth, whence there is only one branch of the flag $\Phi$. Let $b_0=\{t=0\}$ be the origin on $B=\Ab^1_t$. Since $I\ne 0$, we see that $\pi(X^0)=b_0$, so, the morphism $\pi$ is compatible with the flags $\Phi$ and $(b_0\in B)$.

It is clear that $\res_{\Phi}(f^i\omega)={\rm CT}(f^i)$ for any $i\in\Z$. Since $f=z^I/g$, $g\in k[z_1,\ldots,z_n]$, $g(0)\ne 0$, and $I\ne 0$, we see that $\CT(f^i)=0$ for $i>0$. Thus, we have the equalities
$$
\mbox{$\sum\limits_{i\in\Z}\res_{\Phi}(f^{-i}\omega)t^i=\sum\limits_{i\geqslant 0}{\rm CT}(f^{-i})t^i=\sum\limits_{i\geqslant 0}\CT(h^{i})t^i$}\,.
$$
Since $\frac{df}{f}\wedge\alpha=\omega$, we see that the class ${[\alpha]\in H^{n-1}_{dR}\big(k(X)/k(B)\big)}$ corresponds to the class ${[f\omega]\in \Omega^n_{k(X)}/\big(df\wedge d\,\Omega^{n-2}_{k(X)}\big)}$. Thus, we conclude by Theorem~\ref{theor:onedim}.
\end{proof}


\begin{thebibliography}{99}

\bibitem[Bei80]{Bei}
A.\,A.\,Beilinson, ``Residues and ad\`eles'', {\it Funct. Anal. Appl.}, {\bf 14}:1 (1980), 34--35.

\bibitem[Beu83]{Beu83}
F.\,Beukers, ``Irrationality of $\pi^2$, periods of an elliptic curve and $\Gamma^1(5)$'', {\it Approximations diophantiennes
et nombres transcendants, Colloq. Luminy/Fr. 1982, Prog. Math.}, {\bf 31}, 47--66.

\bibitem[BP84]{BP84}
F.\,Beukers, C.\,A\,.M.\,Peters, ``A family of K3 surfaces and $\zeta(3)$'', {\it J. Reine Angew. Math.}, {\bf 351} (1984), 42--54.

\bibitem[BS85]{BS85}
F.\,Beukers, J.\,Stienstra, ``On the Picard--Fuchs equation and the formal Brauer group of certain
elliptic K3 surfaces'', {\it Math. Ann.}, {\bf 271} (1985), 269--304.

\bibitem[BLS13]{BLS}
A.\,Bostan, P.\,Lairez, B.\,Salvy, ``Creative telescoping for rational functions using the Griffiths--Dwork method'', {\it ISSAC} (2013), 93--100.

\bibitem[BLS17]{BLS2}
A.\,Bostan, P.\,Lairez, B.\,Salvy, ``Multiple binomial sums'', {\it J. Symbolic Comput.}, {\bf 80}(2) (2017), 351--386.

\bibitem[BGW16]{BGW}
O.\,Braunling, M.\,Groechenig, J.\,Wolfson, ``Geometric and analytic structures on the higher ad\`eles'', {\it Res. Math. Sci.}, {\bf 3} (2016), Article 22.

\bibitem[CCGGK14]{CCGGK}
T.\,Coates, A.\,Corti, S.\,Galkin, V.\,Golyshev, A.\,M.\,Kasprzyk, ``Mirror symmetry and Fano manifolds'', in {\it European Congress of Mathematics (Krak\'ow, 2012)}, European Mathematical Society, Z\"urich (2014), 285--300.


\bibitem[Cle80]{Cle}
H.\,Clemens, ``A scrapbook of complex curve theory'', {\it University Series in Mathematics Plenum Press}, New York-London, (1980).

\bibitem[GKZ89]{GKZ}
I.\,M.\,Gelfand, M.\,M.\,Kapranov, A.\,V.\,Zelevinskii, ``Hypergeometric functions and toral manifolds'', {\it Funct. Anal. Appl.}, {\bf 23}:2 (1989), 94--106.

\bibitem[GGO13]{GorOv}
H.\,Gillet, S.\,Gorchinskiy, A.\,Ovchinnikov, ``Parameterized Picard--Vessiot extensions and Atiyah extensions'', {\it Adv. Math.}, {\bf 238} (2013), 322--411.

\bibitem[GO15]{GOSbMath}
S.\,O.\,Gorchinskiy, D.\,V.\,Osipov, ``A higher-dimensional Contou-Carr\`ere symbol: local theory'', {\it Sb. Math.}, {\bf 206}:9 (2015), 1191--1259.

\bibitem[GO16a]{GO}
S.\,O.\,Gorchinskiy, D.\,V.\,Osipov, ``Continuous homomorphisms between algebras of iterated Laurent series over a ring'', {\it Proc. Steklov Inst. Math.}, {\bf 294} (2016), 47--66.

\bibitem[GO16b]{GOFunc}
S.\,O.\,Gorchinskiy, D.\,V.\,Osipov, ``Higher-dimensional Contou-Carr\`ere symbol and continuous automorphisms'', {\it Funct. Anal. Appl.}, {\bf 50}:4 (2016), 268--280.

\bibitem[GO20]{GOUMN}
S.\,O.\,Gorchinskiy, D.\,V.\,Osipov, ``Iterated Laurent series over rings and the Contou-Carr\`ere symbol'', {\it Russian Math. Surveys}, {\bf 75}:6 (2020), 995--1066.

\bibitem[Gr69]{Griffiths}
P.\,A.\,Griffiths, ``On the periods of certain rational integrals, I, II'', {\it Ann. of Math.}, {\bf 90} (1969), 460--495 and 496--541.

\bibitem[Kat77]{Kato1}
K.\,Kato, ``A generalization of local class field theory by using $K$-groups. I'', {\it Proc. Japan Acad. Ser. A Math. Sci.} {\bf 53}:4 (1977), 140--143.

\bibitem[Kat79]{Kato2}
K.\,Kato, ``A generalization of local class field theory by using $K$-groups. I'', {\it J. Fac. Sci. Univ. Tokyo Sect. IA Math.}, {\bf 26}:2 (1979), 303--376.

\bibitem[Katz]{Katz}
N.\,Katz, ``Nilpotent connections and the monodromy theorem: applications of a result of Turrittin'', {\it Publ. Math. de l’I.H.\'E.S.}, {\bf 39} (1970), 175--232.

\bibitem[KO68]{KO}
N.\,M.\,Katz, T.\,Oda, ``On the differentiation of de Rham cohomology classes with respect to parameters'', {\it J. Math. Kyoto Univ.}, {\bf 8}:2 (1968), 199--213.

\bibitem[Lai16]{Lai}
P.\,Lairez, ``Computing periods of rational integrals'', {\it Math. Comp.}, {\bf 85} (2016), 1719--1752.

\bibitem[Lip88]{Lip}
L.\,Lipshitz, ``The diagonal of a $D$-finite power series is $D$-finite'', {\it J. Algebra}, {\bf 113}(2) (1988), 373--378.

\bibitem[Lom82]{Lom}
V.\,G.\,Lomadze, ``On residues in algebraic geometry'', {\it Mathematics of the USSR-Izvestiya}, {\bf 19}:3 (1982), 495--520.

\bibitem[Mor12]{Mor}
M.\,Morrow, ``An introduction to higher dimensional local fields and adeles'', preprint arXiv:1204.0586 (2012).

\bibitem[Osi97]{OsiMat}
D.\,V. Osipov, ``Adele constructions of direct images of differentials and symbols'', {\it Sb. Math.}, {\bf 188}:5 (1997), 697--723.

\bibitem[Osi07]{Osi}
D.\,Osipov, ``$n$-dimensional local fields and adeles on $n$-dimensional schemes'', {\it London Math. Soc. Lect. Note Ser.}, {\bf 347} (2007), 131--164.

\bibitem[Par75]{Par1}
A.\,N.\,Parshin, ``Class fields and algebraic $K$-theory'', {\it Uspehi Mat. Nauk}, {\bf 30}:1 (1975), 253--254.

\bibitem[Par76]{Par2}
A.\,N.\,Parshin, ``On the arithmetic of two-dimensional schemes. I. Distributions and residues'', {\it Math. USSR-Izv.}, {\bf 10}:4 (1976), 695--729.

\bibitem[Par83]{Par3}
A.\,N.\,Parshin, ``Chern classes, ad\`eles and $L$-functions'', {\it J. Reine Angew. Math.}, {\bf 341} (1983), 174--192.

\bibitem[Prz07]{Prz07}
V.\,V.\,Przyjalkowski, ``On Landau--Ginzburg models for Fano varieties'', {\it Commun. Number Theory Phys.}, {\bf 1}:4 (2007), 713--728.

\bibitem[Sti07]{Sti07}
J.\,Stienstra, ``GKZ hypergeometric structures'', in {\it Arithmetic and Geometry Around Hypergeometric Functions}, Progr. Math., {\bf 260}, Birkh\"auser, Basel (2007), 313--371.

\bibitem{Tsi92}
A.~K. Tsikh, \emph{Multidimensional Residues and Their Applications}, Translations of Mathematical Monographs, vol.~103,
American Mathematical Society, Providence, RI, 1992.

\bibitem[vdPS03]{vdPS}
M.\,van der Put, M.\,F.\,Singer, ``Galois theory of linear differential equations'', {\it Grundlehren Math. Wiss.}, {\bf 328}, Springer-Verlag, Berlin (2003).

\bibitem[Yek92]{Yek}
A.\,Yekutieli, ``An explicit construction of the Grothendieck residue complex'', {\it Ast\'erisque}, {\bf 208} (1992).

\end{thebibliography}
\end{document}